\documentclass[10pt]{article}
\PassOptionsToPackage{table,xcdraw,dvipsnames}{xcolor}
\PassOptionsToPackage{left=1.5cm,right=1.5cm,top=1.5cm,bottom=2cm}{geometry}
\usepackage{color,amsmath,bookmark,mathrsfs,amsfonts,enumitem,amsthm,mathabx,nicefrac,amssymb,graphicx,float,soul,cite,makecell,caption,hyperref,cleveref,titlesec,nicematrix,stackengine,multicol,longtable}
\usepackage{xcolor,geometry,tikz,etoolbox,tabularx,array,booktabs,arydshln}
\usepackage[pagewise,mathlines]{lineno}

\definecolor{Nblue}{HTML}{0080ff}
\definecolor{NewGreen}{rgb}{0, 0.501, 0}
\definecolor{Red1}{rgb}{0.858, 0.188, 0.478}
\definecolor{Pchg}{RGB}{128,0,170}

\hypersetup{colorlinks,citecolor=Nblue,linkcolor=NewGreen,filecolor=magenta,urlcolor=blue}
\newcommand{\thmpair}[1]{\thmpairsplit#1\relax}
\def\thmpairsplit#1=#2\relax{\newtheorem{#1}{#2}}
\forcsvlist{\thmpair}{theorem=Theorem,proposition=Proposition,definition=Definition,%
example=Example,lemma=Lemma,corollary=Corollary,solution=Solution,%
remark=Remark,property=Property}
\newtheoremstyle{claim}{\topsep}{\topsep}{}{}{\itshape}{.}{.5em}%
  {\thmname{#1}\thmnumber{ #2}\thmnote{ (#3)}}
\theoremstyle{claim}
\everymath{\displaystyle}
\allowdisplaybreaks[4]

\def\r0{\mathcal{R}_0}

\def\gavg{\tau_{\rm avg}}

\def\sech{{\rm sech}}

\title{Stability, Hopf Bifurcation and Hysteresis in an Inertial Two-Neuron Network with Discrete and Distributed Delays}
 
\author{
Isam Al-Darabsah\footnote{Department of Mathematics and Statistics, Faculty of Science and Arts, Jordan University of Science and Technology, P.O. Box 3030, Irbid 22110, Jordan.}\textsuperscript{ ,}\footnotemark[5]
\hspace{0.5cm}
Bootan Rahman\footnote{Mathematics Unit, School of Science and Engineering, University of Kurdistan Hewler (UKH), Erbil 44001, Iraq.}\textsuperscript{ ,}\footnote{Corresponding author}\textsuperscript{ ,}\footnotemark[5]
 \hspace{0.5cm}
Hussam Alothman\footnote{Mechanical and Industrial Engineering Department, Al-Ahliyya Amman University, Amman, Jordan.}\textsuperscript{ ,}\footnote{Emails: imaldarabsah@just.edu.jo (I. Al-Darabsah), bootan.rahman@ukh.edu.krd (B. Rahman), h.alothman@ammanu.edu.jo  (H. Alothman).}
}

\date{}

\begin{document}

\maketitle
 
\begin{abstract}
We study a model of two neurons with inertial coupling, a discrete delay in the self-feedback, and a distributed delay in the coupling. For a general delay kernel, we determine the steady states and show that the trivial steady state is unstable when the product of the neuron gains exceeds one. When this product passes one, the nonzero steady states bifurcate from the trivial one, which changes from stable to unstable under a condition on the remaining characteristic roots. For the weak gamma kernel, we use the linear chain trick to obtain a system with a single discrete delay, in which the distributed delay acts as a first-order low-pass filter on the coupling. When the discrete delay is zero, we determine the stability of all steady states and show that the filter alone can destabilize the anti-phase mode under weak damping. For positive discrete delays, we derive the critical delays and the transversality condition. When the effective coupling is sufficiently small, every crossing is destabilizing, and the steady state is stable for discrete delays below the first critical delay and unstable above it. At all steady states, we use center-manifold and normal-form calculations to derive explicit formulas for the direction of Hopf bifurcation and the stability, amplitude, and period of the bifurcating periodic solutions. Independent numerical computations reproduce the critical delays and normal-form predictions with high accuracy. At the first crossings of the trivial steady state, the computations show supercritical Hopf bifurcations that give rise to anti-phase or in-phase oscillations, depending on the filter rate. At the nonzero steady states, the first Hopf bifurcation can be subcritical or supercritical, depending on the parameters. In a subcritical case, a large-amplitude anti-phase periodic solution coexists with the nonzero steady states and produces hysteresis.
\end{abstract}


 \section{Introduction}
\label{sec:1}
Neural network models are used in associative memory, image processing, pattern recognition, parallel computation and optimization, and their dynamics has been studied extensively. Several classes of models have been developed for these applications, among them Hopfield networks, cellular neural networks, Cohen--Grossberg networks and bidirectional associative memory networks \cite{JJ11,JC08,WJ10}.
Time delays arise in such networks from the finite speed of signal transmission and switching. They can degrade the performance of a network and destabilize hardware implementations through oscillations and other instabilities. A discrete delay describes small circuits with few neurons well. Networks with a spatial extent, in contrast, contain pathways of different lengths and conduction velocities, which produces a distribution of propagation delays and leads to models with distributed delays \cite{TH87}. A delta kernel recovers the discrete delay, so the distributed formulation contains the discrete one as a special case.

Networks with discrete delays \cite{DJY13,DXL13,FW08,GZ01,JJ13,XTM11,YL10}, with distributed delays \cite{WJ10,GMR08,KGK11,LLC04,LWW01,YB11}, and with both kinds of delay \cite{BH12,DXL12,LH11,RF04,ZH07,ZWLY09,RKB15} have been studied in many works. Faria \cite{F00} and Wei and Ruan \cite{WR99} used the center manifold theorem to analyze local stability and Hopf bifurcation. Du et al. \cite{DXL13} studied a discrete-time bidirectional ring network with delay and obtained, from its characteristic equation, the asymptotic stability of the origin and the existence of Neimark--Sacker bifurcations. Liao et al. \cite{LWW01} showed that a general network with distributed delay undergoes a Hopf bifurcation when the delay crosses a critical value, and in \cite{LLC04} they analyzed a two-neuron system with distributed delays in the frequency domain, both theoretically and numerically. Karmeshu et al. \cite{KGK11} formulated a single-neuron model as a stochastic integro-differential equation with a distributed delay, whose solution is a non-Markovian process, and studied how a gamma-distributed kernel affects the stochastic dynamics of the membrane potential. Ruan and Filfil \cite{RF04} studied the stability of steady states and the existence of oscillations through Hopf bifurcation for systems with several discrete and distributed delays. Zhu and Huang \cite{ZH07} and Li and Hu \cite{LH11} studied stability and Hopf bifurcation in a neuron network and in a tri-neuron network with discrete and distributed delays, and Bi and Hu \cite{BH12} studied the linear stability of the trivial solution and Hopf bifurcation in a generalized two-neuron network with discrete and continuous delays. Rahman et al. \cite{RKB15} derived the characteristic equation of the trivial steady state for coupled neural networks with discrete and distributed delays and a general kernel. For delta, uniform and weak gamma kernels they obtained explicit stability conditions, which show that stability depends on the synaptic weights, on the strength of the connection between the two subnetworks and on the delays in the connection.

Babcock and Westervelt \cite{BW87} introduced the following model of two neurons with inertial coupling:
\begin{equation}\label{sys1}
\begin{array}{l}
\displaystyle{\frac{dx_1(t)}{dt}=x_3(t)}, \\ \\
\displaystyle{\frac{dx_2(t)}{dt}=x_4(t)}, \\ \\
\displaystyle{\frac{dx_3(t)}{dt}=-2\xi x_3(t)- x_1(t)+A_2 \tanh(x_2(t))},\\ \\
\displaystyle{\frac{dx_4(t)}{dt}=-2\xi x_4(t)- x_2(t)+A_1\tanh(x_1(t)) },
\end{array}
\end{equation}
Here $x_1$ and $x_2$ are the input voltages of the two neurons, and $x_3=x_1'$ and $x_4=x_2'$ are their rates of change. Each neuron is a damped oscillator with damping factor $\xi>0$, its output is the hyperbolic tangent of its input, and the gain $A_i>0$ sets the strength of this nonlinearity; see \cite{BW87} for the physical meaning of the parameters. Lin et al. \cite{LL97} determined the direction of the Hopf bifurcation of the periodic solutions of~\eqref{sys1}. Xu and Li \cite{XL12} placed a single delay $\tau$ both in the self-feedback and in the mutual coupling
\begin{equation}\label{sys2}
\begin{array}{l}
\displaystyle{\frac{dx_1(t)}{dt}=x_3(t)}, \\ \\
\displaystyle{\frac{dx_2(t)}{dt}=x_4(t)}, \\ \\
\displaystyle{\frac{dx_3(t)}{dt}=-2\xi x_3(t)- x_1(t-\tau)+A_2 \tanh(x_2(t-\tau))},\\ \\
\displaystyle{\frac{dx_4(t)}{dt}=-2\xi x_4(t)- x_2(t-\tau)+A_1\tanh(x_1(t-\tau)) },
\end{array}
\end{equation}
and analyzed the stability and Hopf bifurcation of the resulting system. In the present paper we separate the two delay mechanisms. The self-feedback of each neuron keeps the discrete delay $\tau$, whereas the input that each neuron receives from the other is averaged over the past by a distributed delay inside the coupling nonlinearity:
\begin{equation}\label{sys3}
\begin{array}{l}
\displaystyle{\frac{dx_1(t)}{dt}=x_3(t)}, \\ \\
\displaystyle{\frac{dx_2(t)}{dt}=x_4(t)}, \\ \\
\displaystyle{\frac{dx_3(t)}{dt}=-2\xi x_3(t)- x_1(t-\tau)+A_2 \tanh \left[ \int_0^{\infty} g(s) x_2(t-s)ds \right]},\\ \\
\displaystyle{\frac{dx_4(t)}{dt}=-2\xi x_4(t)- x_2(t-\tau)+A_1\tanh  \left[ \int_0^{\infty} g(s) x_1(t-s)ds \right] },
\end{array}
\end{equation}
Here the kernel $g\ge0$ of the distributed delay describes how strongly past states of the other neuron influence the present input, and it is normalized so that $\int_0^{\infty}g(s)\,ds=1$. Gamma kernels are the standard choice \cite{C77}. The weak kernel $g(s)=\gamma e^{-\gamma s}$ and the strong kernel $g(s)=\gamma^2 s\,e^{-\gamma s}$, with $\gamma>0$, are the cases $k=1$ and $k=2$ of the Gamma kernel~\eqref{eq:gamma_weak_kernel} used in Section~\ref{sec:weak}.

In this work, we first study system~\eqref{sys3} with a general distribution kernel in Section~\ref{sec:2}. We determine the steady states, derive the characteristic equation at the trivial steady state, and provide conditions for instability and steady-state bifurcation. In Section~\ref{sec:weak}, we consider the weak Gamma kernel, for which the linear chain trick transforms system~\eqref{sys3} into a system of delay differential equations with a single discrete delay. For this system, we study the stability of all steady states at $\tau=0$, derive the conditions for Hopf bifurcation, determine the critical delays and the transversality condition, and interpret the distributed delay as a first-order low-pass filter. We also show that, when the effective coupling is below one, the stability region is bounded by the first critical delay, and that all solutions are bounded for $\tau$ below the delay at which the uncoupled neuron loses stability. In Section~\ref{sec:3}, we use center-manifold and normal-form theory to obtain explicit formulae for the direction, stability, amplitude, and period of the bifurcating periodic solutions at both the trivial and nonzero steady states. In Section~\ref{sec:4}, we verify the analytical results numerically using independent methods and explore dynamics beyond the local analysis, including, for one parameter set, a subcritical Hopf bifurcation at the nonzero steady states with coexistence of attractors and hysteresis, as well as the influence of the filter rate on which oscillation mode appears first. Conclusions are given in Section~\ref{sec:5}.

\section{Stability analysis with general distribution kernel}
\label{sec:2}
In this section, we establish the existence of steady states of system~\eqref{sys3}, study the stability of the trivial steady state, and obtain conditions for the occurrence of a steady-state bifurcation. Throughout, the kernel $g$ is nonnegative, satisfies $\int_0^\infty g(s)\,ds=1$, and has finite mean delay
\[
\gavg=\int_0^\infty s\,g(s)\,ds<\infty .
\]
This assumption suffices for Theorems~\ref{thm:equilibria}, \ref{lem2} and~\ref{thm:unstable}. The local stability results, Theorems~\ref{thm:simple} and~\ref{th3}, require a phase space for the unbounded delay and a spectral theory on it. For these two results we assume in addition that $g$ has an exponential moment,
\begin{equation}\label{eq:expmoment}
\int_0^\infty e^{\delta_0 s}g(s)\,ds<\infty\quad\text{for some }\delta_0>0,
\end{equation}
and we use the fading-memory space $C_\eta$ of continuous histories $\phi:(-\infty,0]\to\mathbb R^4$ for which $e^{\eta\theta}\phi(\theta)$ is bounded and uniformly continuous on $(-\infty,0]$, with $0<\eta<\delta_0$. Under~\eqref{eq:expmoment}, the Laplace transform $\hat G(\lambda)=\int_0^\infty e^{-\lambda s}g(s)\,ds$ of the kernel is analytic in $\operatorname{Re}(\lambda)>-\delta_0$, the spectrum of the linearization~\eqref{eqs1} in $\operatorname{Re}(\lambda)>-\eta$ consists of the roots of the characteristic equation~\eqref{eq:char}, and the principle of linearized stability holds in $C_\eta$ \cite{DG12}. The weak Gamma kernel of Section~\ref{sec:weak} satisfies~\eqref{eq:expmoment} for every $\delta_0<\gamma$.

We first have the following theorem on the existence of the steady states of system~\eqref{sys3}.

\begin{theorem}\label{thm:equilibria}
Let $A_1,A_2>0$. Then $E_0=(0,0,0,0)$ is a steady state of system~\eqref{sys3} for all parameter values. If $A_1A_2\le1$, it is the only steady state. If $A_1A_2>1$, system~\eqref{sys3} has exactly two further steady states, $E_+=(p,q,0,0)$ and $E_-=(-p,-q,0,0)$, where $p>0$ is the unique positive solution of~\eqref{eq:fixed_pt_map} and $q=A_1\tanh p>0$.
\end{theorem}

\begin{figure}[htp]
	    \centering
			 \includegraphics[width=1\textwidth]{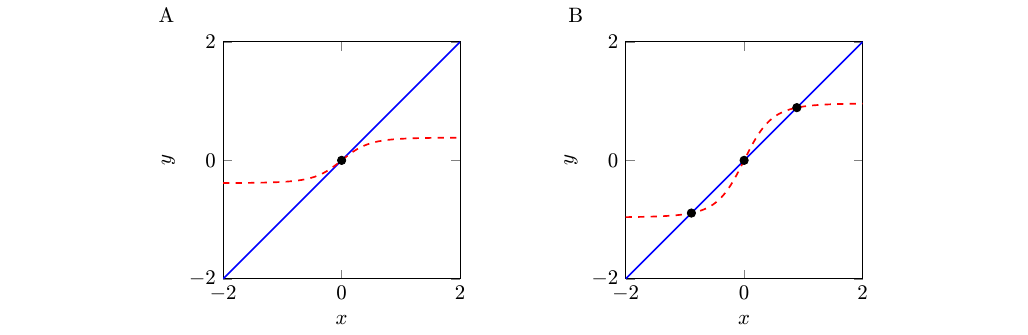}
	\caption {(A) For $A_1A_2\le1$, $E_0$ is the only steady state. (B) For $A_1A_2>1$, there are three steady states, $E_0$ and the pair $E_\pm$.}
	\label{SS}
\end{figure}

\begin{proof}
Since $\int_0^\infty g(s)\,ds=1$, a constant solution satisfies $\int_0^\infty g(s)x_j(t-s)\,ds=x_j$, $j=1,2$. Hence, the steady states of~\eqref{sys3} are given by $x_3=x_4=0$, $x_1=A_2\tanh(x_2)$ and $x_2=A_1\tanh(x_1)$. Eliminating $x_2$, we have
\begin{equation}\label{eq:fixed_pt_map}
x_1=y_2(x_1),\qquad y_2(x):=A_2\tanh\bigl(A_1\tanh x\bigr),
\end{equation}
and $x_2=A_1\tanh(x_1)$ is then determined uniquely. Conversely, every solution $x_1$ of~\eqref{eq:fixed_pt_map} gives a steady state with $x_2=A_1\tanh(x_1)$, because $A_2\tanh(x_2)=y_2(x_1)=x_1$.

The function $y_2$ is odd, satisfies $|y_2|<A_2$, and $y_2'(0)=A_1A_2$. On $[0,\infty)$, the function $\tanh$ is increasing and strictly concave, and $A_1\tanh x\ge0$. Hence, $y_2$ is strictly increasing and strictly concave on $[0,\infty)$. Since $y_2(0)=0$, strict concavity implies that
\[
h(x):=\frac{y_2(x)}{x}
\]
is strictly decreasing on $(0,\infty)$, with $h(x)\to y_2'(0)=A_1A_2$ as $x\to0^+$ and $h(x)\to0$ as $x\to\infty$. The positive solutions of~\eqref{eq:fixed_pt_map} are exactly the solutions of $h(x)=1$.

If $A_1A_2\le1$, then $h(x)<A_1A_2\le1$ for all $x>0$, so~\eqref{eq:fixed_pt_map} has no positive solution and, since $y_2$ is odd, no negative solution. If $A_1A_2>1$, then $h$ decreases strictly from $A_1A_2>1$ to $0$, so there is exactly one $p>0$ with $h(p)=1$, and $-p$ is the only negative solution. The corresponding values of $x_2$ are $q=A_1\tanh p>0$ and $-q$. This proves the theorem; see Figure~\ref{SS}.
\end{proof}

In the rest of this section, we study the local stability of the trivial steady state $E_0=(0,0,0,0)$ for a general kernel. The linearisation of~\eqref{sys3} about $E_0$ is
\begin{equation}\label{eqs1}
\frac{d{\bf x}(t)}{dt}=L_0{\bf x}(t)+L_1{\bf x}(t-\tau)+M\int_0^{\infty} g(s){\bf x}(t-s)\,ds,
\end{equation}
 with ${\bf x}=(x_1, x_2, x_3, x_4)^T$, where
 \[
 L_0=\left(
 \begin{array}{cccc}
 0 & 0 & 1 & 0 \\
 0 & 0 & 0 & 1 \\
 0 & 0 & -2\xi & 0  \\
 0 & 0 & 0 & -2\xi
  \end{array}
 \right), \quad
 L_1=\left(
 \begin{array}{cccc}
 0 & 0 & 0 & 0 \\
 0 & 0 & 0 & 0 \\
 -1 & 0 & 0 & 0\\
 0 & -1 & 0 & 0
  \end{array}\right), \quad
  M=\left(
  \begin{array}{cccc}
  0 & 0 & 0 & 0 \\
  0 & 0 & 0 & 0 \\
  0 & A_2 & 0 & 0\\
  A_1 & 0 & 0 & 0
  \end{array}\right).
 \]

Substituting ${\bf x}(t)=v e^{\lambda t}$, with $\lambda\in\mathbb{C}$ and $v\in\mathbb{C}^4\setminus\{0\}$, into~\eqref{eqs1} gives
\[
\bigl[\lambda I-L_0-L_1e^{-\lambda \tau}-M\hat{G}(\lambda)\bigr]v=0,
\]
where $I$ is the $4\times 4$ identity matrix and $\hat{G}$ is the Laplace transform of $g$ introduced above. A nontrivial $v$ exists if and only if
\[
\det\bigl[\lambda I-L_0-L_1e^{-\lambda \tau}-M\hat{G}(\lambda)\bigr]
=\bigl(\lambda^2+2\xi\lambda+e^{-\lambda \tau}\bigr)^2-A_1A_2\hat{G}(\lambda)^2=0 .
\]
Set $A=\sqrt{A_1A_2}>0$. The characteristic equation factors as
\begin{equation}\label{eq:char}
\Delta^{G}_+(\lambda,\tau)\,\Delta^{G}_-(\lambda,\tau)=0,
\end{equation}
where
\begin{equation}\label{eqs2}
  \Delta^{G}_\pm(\lambda,\tau)=\lambda^2+2\xi\lambda+e^{-\lambda \tau}\pm A\hat{G}(\lambda).
\end{equation}
Thus, $\lambda$ is a characteristic root if and only if it is a root of $\Delta^{G}_+$ or of $\Delta^{G}_-$. The superscript $G$ distinguishes these functions from the factors $\Delta_\pm$ of Section~\ref{sec:weak}, which contain the additional factor $\lambda+\gamma$.
 Since $g\ge0$, $\hat G(\lambda)$ is real and $0<\hat G(\lambda)\le \hat G(0)=1$ for real $\lambda\ge0$.

 \begin{theorem}
 	\label{lem2}
 $\lambda=0$ is a root of the characteristic equation~\eqref{eqs2} if and only if $A=1$. In this case it is a root of $\Delta^{G}_-$ and not of $\Delta^{G}_+$
 \end{theorem}
 \begin{proof}
 	Since $\hat{G}(0)=\int_0^\infty g(s)\,ds=1$, we have $\Delta^{G}_\pm(0,\tau)=1\pm A$. As $A>0$, $\Delta^{G}_+(0,\tau)=1+A>0$, while $\Delta^{G}_-(0,\tau)=1-A$ vanishes if and only if $A=1$.
  \end{proof}

  Next, we determine a region in the parameter space where the trivial steady state is unstable for any distribution kernel $g$ and any $\tau\geq 0$.
  \begin{theorem}\label{thm:unstable}
  	If $A>1$, then the characteristic equation~\eqref{eqs2} has a positive real root for any distribution kernel and any $\tau\geq 0$. Hence, $E_0$ is unstable.
\end{theorem}
\begin{proof}
	Consider $\Delta^{G}_-$ for real $\lambda\ge0$. It is real and continuous, with $\Delta^{G}_-(0,\tau)=1-A<0$. Since $\hat G(\lambda)\le1$ and $e^{-\lambda\tau}>0$ for $\lambda\ge0$,
	\[
	\Delta^{G}_-(\lambda,\tau)\ge \lambda^2+2\xi\lambda-A\longrightarrow\infty \quad\text{as } \lambda\to\infty .
	\]
	By the intermediate value theorem, there exists $\lambda^*>0$ with $\Delta^{G}_-(\lambda^*,\tau)=0$.
\end{proof}

\begin{theorem}\label{thm:simple}
	Assume~\eqref{eq:expmoment} holds, and let $A=1$. If $\tau\neq 2\xi+\gavg$, then $\lambda=0$ is a simple root of the characteristic equation~\eqref{eqs2}.
\end{theorem}
\begin{proof}
  By Theorem~\ref{lem2}, $\lambda=0$ is a root of $\Delta^{G}_-$ only. Since $\hat G'(\lambda)=-\int_0^\infty s e^{-\lambda s}g(s)\,ds$,
  \[
  \frac{\partial\Delta^{G}_-}{\partial\lambda}(\lambda,\tau)=2\lambda+2\xi-\tau e^{-\lambda \tau}+A\int_{0}^{\infty}s e^{-\lambda s}g(s)\,ds .
  \]
  At $A=1$ and $\lambda=0$ this gives
  \[
  \frac{\partial\Delta^{G}_-}{\partial\lambda}(0,\tau)=2\xi-\tau+\gavg ,
  \]
  which is nonzero whenever $\tau\neq 2\xi+\gavg$. Hence, $\lambda=0$ is a simple root.
\end{proof}

  \begin{theorem}
  	\label{th3}
  	Assume that~\eqref{eq:expmoment} holds, and consider the phase space $C_\eta$. Let $\tau<2\xi+\gavg$, and assume that at $A=1$ every root of~\eqref{eqs2} other than $\lambda=0$ has negative real part. Then there exists $\varepsilon>0$ such that $E_0$ is locally asymptotically stable for $A\in(1-\varepsilon,1)$ and unstable for $A\in(1,1+\varepsilon)$. Thus a steady-state bifurcation occurs at $A=1$.
  \end{theorem}
  \begin{proof}
  By Theorems~\ref{lem2} and~\ref{thm:simple}, $\lambda=0$ is a simple root of $\Delta^{G}_-$ at $A=1$. By the implicit function theorem, there is a $C^1$ branch of roots $\lambda(A)$ of $\Delta^{G}_-$ with $\lambda(1)=0$, which is real because $\Delta^{G}_-$ is real for real $\lambda$. Since $\partial\Delta^{G}_-/\partial A=-\hat G(\lambda)$,
  	\[
  	\frac{d\lambda}{dA}=\frac{\hat G(\lambda)}{\partial\Delta^{G}_-/\partial\lambda}.
  	\]
  	At $A=1$ and $\lambda=0$,
  	\[
  	\frac{d\lambda}{dA}\Big|_{A=1}=\frac{1}{2\xi-\tau+\gavg}>0
  	\]
  	because $\tau<2\xi+\gavg$. Hence, $\lambda(A)<0$ for $A$ slightly below $1$ and $\lambda(A)>0$ for $A$ slightly above $1$. By assumption, all other roots at $A=1$ lie in $\operatorname{Re}(\lambda)<0$. Since $\hat G$ is analytic and bounded in $\operatorname{Re}(\lambda)\ge-\delta$ for $0<\delta<\eta$ and $|e^{-\lambda\tau}|\le e^{\delta\tau}$ there, the term $\lambda^2$ dominates $\Delta^{G}_\pm$ for large $|\lambda|$ in this half-plane. Hence, only finitely many roots lie in $\operatorname{Re}(\lambda)\ge-\delta$, and they depend continuously on $A$. Therefore, for $A$ close to $1$, no other root reaches $\operatorname{Re}(\lambda)\ge0$, and the principle of linearized stability in $C_\eta$ \cite{DG12} proves the claim.
  \end{proof}

\begin{figure}[htp]
  \centering
  \includegraphics[width=0.35\textwidth]{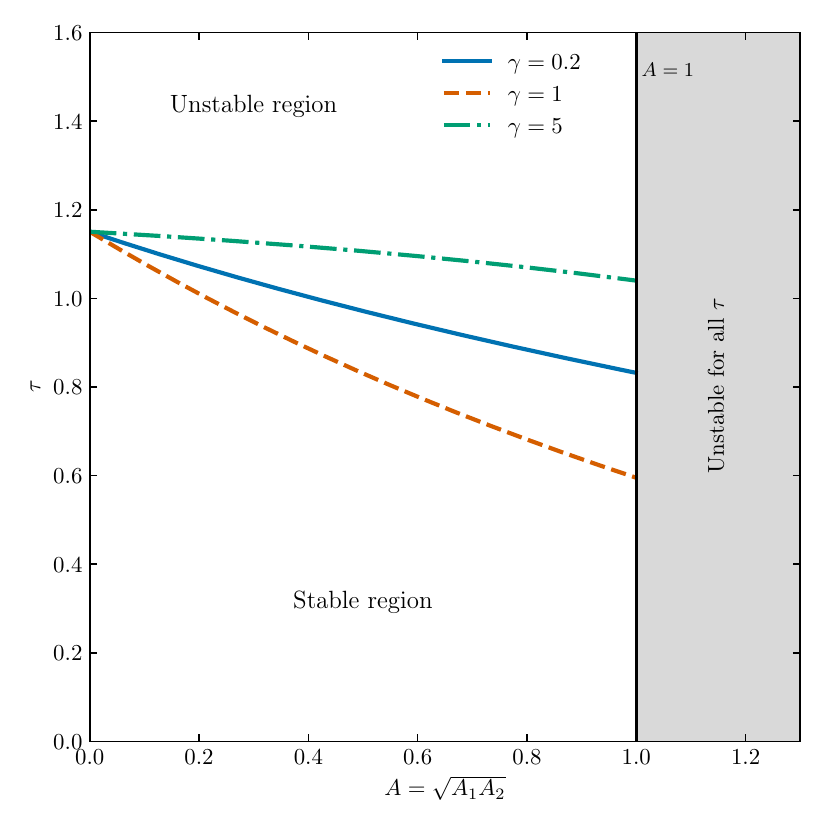}
  \caption{Illustration of the stability region of $E_0$ in the $(A,\tau)$ plane for system~\eqref{sys3} with the weak Gamma kernel in \eqref{eq:gamma_weak_kernel}. For each $\gamma$, $E_0$ is locally asymptotically stable below the curve $\tau=\tau(A)$ and unstable above it. For $A>1$, $E_0$ is unstable for all $\tau\ge0$.}
\label{fig:weak_region}
\end{figure}

The hypothesis on the remaining roots in Theorem~\ref{th3} cannot be dropped, because a pair of complex roots of $\Delta^{G}_+$ or $\Delta^{G}_-$ may lie in the right half-plane while $\tau<2\xi+\gavg$. For the weak Gamma kernel, Figure~\ref{fig:weak_region} and Subsection~\ref{subsec:num-chart} show how this hypothesis restricts $\tau$.
 In the next section, we specify the kernel to be the weak Gamma distribution to obtain more explicit analytical results.

\newpage
\section{Weak Gamma distribution kernel}\label{sec:weak}
Notice that the condition $\int_0^{\infty} g(s)\,ds=1$ implies that the algebraic equation determining the equilibria of~\eqref{sys3} is identical to that of the corresponding discrete-delay system. In this section, we consider the case of the weak Gamma distribution kernel, which is a simple and widely used distribution kernel in the literature \cite{C77}.

The Gamma distribution kernel can be written in the form
\begin{equation}\label{eq:gamma_weak_kernel}
  g(s)=g_\gamma^{(k)}(s) = \frac{s^{k-1}\gamma^k e^{-\gamma s}}{(k-1)!}. 
\end{equation}
Then system~\eqref{sys3} becomes
\begin{equation}\label{main_model_gamma_v1}
\begin{aligned}
\frac{dx_1(t)}{dt} &= x_3(t), \\
\frac{dx_2(t)}{dt} &= x_4(t), \\
\frac{dx_3(t)}{dt} &= -2\xi x_3(t) - x_1(t-\tau)+ A_2 \tanh\big[z_1^{(k)}(t)\big], \\
\frac{dx_4(t)}{dt} &= -2\xi x_4(t) - x_2(t-\tau)+ A_1 \tanh\big[z_2^{(k)}(t)\big], \\
z_1^{(k)}(t) &= \int_0^\infty\frac{s^{k-1}\gamma^k e^{-\gamma s}}{(k-1)!}\,x_2(t-s)\, ds, \\
z_2^{(k)}(t) &= \int_0^\infty\frac{s^{k-1}\gamma^k e^{-\gamma s}}{(k-1)!}\,x_1(t-s)\, ds.
\end{aligned}
\end{equation}
The linear chain trick \cite{M78,kuang1993delay} replaces the Gamma-type distributed delay by $k$ auxiliary ordinary differential equations for each neuron. To this end, we differentiate the chain variables $z_i^{(j)}(t)$, $i=1,2$, $j=1,\dots,k$ with respect to $t$, and transform the system of integro-differential equations~\eqref{main_model_gamma_v1} into the following system:
\begin{equation}\label{main_model_gamma_v2}
\begin{aligned}
\frac{dx_1(t)}{dt} &= x_3(t),\\
\frac{dx_2(t)}{dt} &= x_4(t),\\
\frac{dx_3(t)}{dt} &= -2\xi x_3(t)-x_1(t-\tau)+A_2\tanh\!\big[z_1^{(k)}(t)\big],\\
\frac{dx_4(t)}{dt} &= -2\xi x_4(t)-x_2(t-\tau)+A_1\tanh\!\big[z_2^{(k)}(t)\big],\\
\frac{dz_1^{(1)}(t)}{dt} &= \gamma\big(x_2(t)-z_1^{(1)}(t)\big),\\
\frac{dz_1^{(j)}(t)}{dt} &= \gamma\big(z_1^{(j-1)}(t)-z_1^{(j)}(t)\big),\quad j=2,\dots,k,\\
\frac{dz_2^{(1)}(t)}{dt} &= \gamma\big(x_1(t)-z_2^{(1)}(t)\big),\\
\frac{dz_2^{(j)}(t)}{dt} &= \gamma\big(z_2^{(j-1)}(t)-z_2^{(j)}(t)\big),\quad j=2,\dots,k.
\end{aligned}
\end{equation}
Because the discrete delay $\tau$ remains, this is a system of delay differential equations for $\tau>0$; it is a system of ordinary differential equations only for $\tau=0$.

When $k=1$, the kernel is called a weak kernel or exponential distribution kernel. Consequently, system~\eqref{main_model_gamma_v2} reduces to
\begin{equation}\label{main_model_gamma_weak}
\begin{aligned}
\frac{dx_1(t)}{dt} &= x_3(t),\\
\frac{dx_2(t)}{dt} &= x_4(t),\\
\frac{dx_3(t)}{dt} &= -2\xi x_3(t)-x_1(t-\tau)+A_2\tanh\!\big[x_5(t)\big],\\
\frac{dx_4(t)}{dt} &= -2\xi x_4(t)-x_2(t-\tau)+A_1\tanh\!\big[x_6(t)\big],\\
\frac{dx_5(t)}{dt} &= \gamma\big(x_2(t)-x_5(t)\big),\\
\frac{dx_6(t)}{dt} &= \gamma\big(x_1(t)-x_6(t)\big).
\end{aligned}
\end{equation}
Here $x_5(t)= z_1^{(1)}(t)$ and $x_6(t)= z_2^{(1)}(t)$. The auxiliary variables are initialized from the prehistory
\[
x_5(0)=\int_0^\infty\gamma e^{-\gamma s}x_2(-s)\,ds,\qquad x_6(0)=\int_0^\infty\gamma e^{-\gamma s}x_1(-s)\,ds.
\]
The initial data of~\eqref{main_model_gamma_weak} therefore consist of $x_1$ and $x_2$ on $[-\tau,0]$ together with $x_3(0)$, $x_4(0)$, $x_5(0)$ and $x_6(0)$.

We next study the local stability of a general equilibrium $E^*=(p,q,0,0,q,p)$, where $(p,q)=(0,0)$ for $E_0$, $(p,q)$ is as in Theorem~\ref{thm:equilibria} for $E_+$, and $(p,q)$ is replaced by $(-p,-q)$ for $E_-$. Only $\sech p$ and $\sech q$ enter the linearization, so $E_+$ and $E_-$ have the same characteristic equation. Set
\[ u_1=x_1-p,\qquad u_2=x_2-q,\qquad u_3=x_3,\qquad u_4=x_4,\qquad u_5=x_5-q,\qquad u_6=x_6-p. \]
Then the linearized system at $E^*$ is
\begin{align}
u_1'(t)&=u_3(t), \nonumber\\
u_2'(t)&=u_4(t), \nonumber\\
u_3'(t)&=-2\xi u_3(t)-u_1(t-\tau)+A_2\sech^2(q)\,u_5(t), \label{eq:linearized_filtered_system}\\
u_4'(t)&=-2\xi u_4(t)-u_2(t-\tau)+A_1\sech^2(p)\,u_6(t), \nonumber\\
u_5'(t)&=\gamma\bigl(u_2(t)-u_5(t)\bigr), \nonumber\\
u_6'(t)&=\gamma\bigl(u_1(t)-u_6(t)\bigr). \nonumber
\end{align}
The characteristic equation associated with equation~\eqref{eq:linearized_filtered_system} is
\[ \left[(\lambda+\gamma)\left(\lambda^2+2\xi\lambda+e^{-\lambda\tau}\right)\right]^2-\gamma^2A_1A_2\sech^2(p)\;\sech^2(q)=0. \]
Equivalently,
\[ \Delta_+(\lambda)\Delta_-(\lambda)=0, \]
where
\[ \Delta_\pm(\lambda)=(\lambda+\gamma)\left(\lambda^2+2\xi\lambda+e^{-\lambda\tau}\right)\pm \gamma\sqrt{A_1A_2}\,\sech(p)\;\sech(q). \]
We write $K=\sqrt{A_1A_2}\,\sech(p)\,\sech(q)$ for the coupling constant and $\Delta_{\pm1}$ for $\Delta_\pm$, so that $\Delta_s(\lambda)=(\lambda+\gamma)(\lambda^2+2\xi\lambda+e^{-\lambda\tau})+s\gamma K$ for $s=\pm1$. At $E_0$, $p=q=0$, so $K=A:=\sqrt{A_1A_2}$ and $\Delta_\pm(\lambda)=(\lambda+\gamma)\Delta^{G}_\pm(\lambda,\tau)$, where $\Delta^{G}_\pm$ is the general-kernel characteristic function~\eqref{eqs2} with $\hat G(\lambda)=\gamma/(\gamma+\lambda)$. Hence, Theorems~\ref{lem2}--\ref{th3} apply to $E_0$ with $A=\sqrt{A_1A_2}$. In particular, $E_0$ is unstable for all $\tau\ge0$ if $A_1A_2>1$ (Theorem~\ref{thm:unstable}), and $\lambda=0$ is a root if and only if $A_1A_2=1$ (Theorem~\ref{lem2}).

\begin{remark}
For $E_0$, notice that the case $A_1A_2<1$ gives $\Delta_\pm(0)>0$, so $\lambda=0$ is not an eigenvalue and no steady-state bifurcation can occur. Moreover, if $E_0$ is stable at $\tau=0$, any loss of stability as $\tau$ increases must occur through a pair of roots crossing the imaginary axis through a Hopf bifurcation, which depends on $\xi$, $\gamma$, and $\tau$.
\end{remark}

Now, we consider the case when $\tau=0$. The characteristic equations corresponding to $E^*$ can be written as
\[ \lambda^3+(2\xi+\gamma)\lambda^2+(1+2\xi\gamma)\lambda+\gamma\left(1\pm\sqrt{A_1A_2}\,\sech(p)\;\sech(q)\right)=0. \]
Notice that constant coefficient with the negative sign is positive if and only if
\[ \sqrt{A_1A_2}\,\sech(p)\;\sech(q)<1. \]
In addition, the product of the coefficient of $\lambda^2$ and the coefficient of $\lambda$ is greater than the product of the coefficient of $\lambda^3$ and the constant term if and only if
\[ (2\xi+\gamma)(1+2\xi\gamma)>\gamma\left(1+\sqrt{A_1A_2}\,\sech(p)\;\sech(q)\right). \]
Define
\begin{equation}\label{eq:function_H}
\mathcal H(\xi,\gamma)=\frac{(2\xi+\gamma)(1+2\xi\gamma)}{\gamma}-1=\frac{2\xi}{\gamma}+4\xi^2+2\xi\gamma.
\end{equation}
Then by the Routh--Hurwitz criterion, we obtain the following delay-free stability result.

\begin{theorem}\label{thm:local_stability}
Assume $\tau=0$. The nonzero equilibria $E_+$ and $E_-$ are locally asymptotically stable if
\[ \sqrt{A_1A_2}\,\sech(p)\;\sech(q)<\mathcal H(\xi,\gamma), \]
and unstable if $\sqrt{A_1A_2}\,\sech(p)\;\sech(q)>\mathcal H(\xi,\gamma)$. The equilibrium $E_0$ is locally asymptotically stable if
\[ \sqrt{A_1A_2}<\min\{1,\mathcal H(\xi,\gamma)\}, \]
and unstable if $\sqrt{A_1A_2}>\min\{1,\mathcal H(\xi,\gamma)\}$.
\end{theorem}
\begin{proof}
Recall that $K=\sqrt{A_1A_2}\,\sech(p)\,\sech(q)$. For $\tau=0$, system~\eqref{main_model_gamma_weak} is a system of ordinary differential equations, and the characteristic equation at $E^*$ factors into the two cubics
\[
\chi_\pm(\lambda)=\lambda^3+(2\xi+\gamma)\lambda^2+(1+2\xi\gamma)\lambda+\gamma(1\pm K).
\]
By the Routh--Hurwitz criterion, all roots of a real cubic $\lambda^3+\alpha_2\lambda^2+\alpha_1\lambda+\alpha_0$ lie in the open left half-plane if and only if $\alpha_2>0$, $\alpha_0>0$ and $\alpha_2\alpha_1>\alpha_0$. For both cubics, $\alpha_2=2\xi+\gamma>0$ and $\alpha_1=1+2\xi\gamma>0$.

For $\chi_+$, the constant term $\gamma(1+K)$ is positive, and the condition $(2\xi+\gamma)(1+2\xi\gamma)>\gamma(1+K)$ is equivalent to
\[
K<\frac{(2\xi+\gamma)(1+2\xi\gamma)}{\gamma}-1=\mathcal H(\xi,\gamma).
\]
For $\chi_-$, the constant term $\gamma(1-K)$ is positive if and only if $K<1$. In that case the remaining condition holds automatically, because
\[
(2\xi+\gamma)(1+2\xi\gamma)=\gamma+2\xi+4\xi^2\gamma+2\xi\gamma^2>\gamma\ge\gamma(1-K).
\]
Hence, all characteristic roots lie in the open left half-plane if and only if $K<\min\{1,\mathcal H(\xi,\gamma)\}$, and by the principle of linearized stability $E^*$ is then locally asymptotically stable.

Suppose next that $K>1$. Then $\chi_-(0)=\gamma(1-K)<0$ and $\chi_-(\lambda)\to\infty$ as $\lambda\to\infty$, so $\chi_-$ has a positive real root. Suppose instead that $K>\mathcal H(\xi,\gamma)$. Then $\chi_+$ has positive coefficients and $(2\xi+\gamma)(1+2\xi\gamma)<\gamma(1+K)$. The first column of its Routh array is
\[
1,\qquad 2\xi+\gamma,\qquad \frac{(2\xi+\gamma)(1+2\xi\gamma)-\gamma(1+K)}{2\xi+\gamma},\qquad \gamma(1+K),
\]
which has two sign changes, so $\chi_+$ has two roots with positive real part. In both cases $E^*$ is unstable by the principle of linearized stability. At $E_0$ we have $p=q=0$ and $K=\sqrt{A_1A_2}$, which gives the statement for $E_0$.

For the nonzero equilibria, $\sech$ is even, so $E_+$ and $E_-$ have the same value of $K$, the same characteristic equation and the same stability. We show that $K<1$ at $E_\pm$. The map $y_2(x)=A_2\tanh(A_1\tanh x)$ of the proof of Theorem~\ref{thm:equilibria} satisfies $y_2(0)=0$ and $y_2(p)=p$, and $y_2'$ is strictly decreasing on $[0,\infty)$ because $y_2$ is strictly concave there. Therefore, we have
\[
p=y_2(p)=\int_0^p y_2'(x)\,dx>p\,y_2'(p),
\]
that is, $y_2'(p)<1$. Since $q=A_1\tanh p$,
\[
y_2'(p)=A_2\sech^2(A_1\tanh p)\,A_1\sech^2(p)=A_1A_2\sech^2(p)\,\sech^2(q)=K^2,
\]
so $K<1$. Hence, $\min\{1,\mathcal H(\xi,\gamma)\}$ can be replaced by $\mathcal H(\xi,\gamma)$ at $E_\pm$: these equilibria are locally asymptotically stable if $K<\mathcal H(\xi,\gamma)$ and unstable if $K>\mathcal H(\xi,\gamma)$.
\end{proof}

\begin{remark}\label{rem:threshold}
The two conditions in Theorem~\ref{thm:local_stability} belong to the two factors. At $A=1$, $\Delta_{-1}$ has the zero root of Theorem~\ref{lem2}. At $A=\mathcal H$, the cubic $\lambda^3+(2\xi+\gamma)\lambda^2+(1+2\xi\gamma)\lambda+\gamma(1+A)$ obtained from $\Delta_{+1}$ at $\tau=0$ has the product of its $\lambda^2$- and $\lambda$-coefficients equal to its constant term. It therefore factors as $(\lambda^2+1+2\xi\gamma)(\lambda+2\xi+\gamma)$ and has the purely imaginary roots $\pm i\sqrt{1+2\xi\gamma}$. Since $\mathcal H(\xi,\gamma)\ge4\xi(1+\xi)$, with equality at $\gamma=1$, the oscillatory threshold lies below $A=1$ only when $\xi<(\sqrt2-1)/2\approx0.2071$.
\end{remark}

\begin{remark}\label{rem:boundary}
Theorem~\ref{thm:local_stability} does not cover the case of equality. When $K=\mathcal H(\xi,\gamma)<1$, the linearization at $\tau=0$ has the pair $\pm i\sqrt{1+2\xi\gamma}$ on the imaginary axis and all other roots in the open left half-plane. Then $E^*$ is not exponentially stable, and its stability is decided on the two-dimensional center manifold by the sign of $\operatorname{Re}(c)$, where $c$ is the cubic coefficient~\eqref{eq:nf-c} derived in Section~\ref{sec:3}. That formula is derived for a positive critical delay, but at $\tau=0$ it reduces to the classical expression for ordinary differential equations, because the derivative of the characteristic matrix with respect to $\lambda$ becomes the identity. If $\operatorname{Re}(c)<0$, then $E^*$ is locally asymptotically stable, and if $\operatorname{Re}(c)>0$, it is unstable. For set S3 of Section~\ref{sec:4}, with $\xi=0.1$, $\gamma=1$ and $A_1=A_2=0.44=\mathcal H(\xi,\gamma)$, we obtain $c=-0.03788-0.04149\,i$, so $E_0$ is locally asymptotically stable at this boundary point although it is not exponentially stable. The other boundary, $K=1$, occurs only at $E_0$ with $A_1A_2=1$, where $\lambda=0$ is a characteristic root by Theorem~\ref{lem2}.
\end{remark}

We now derive the Hopf bifurcation conditions when $\tau>0$. For $s\in\{1,-1\}$, recall that
\begin{equation}\label{eq:Delta_s}
\Delta_s(\lambda)=(\lambda+\gamma)\left(\lambda^2+2\xi\lambda+e^{-\lambda\tau}\right)+s\gamma\sqrt{A_1A_2}\,\sech(p)\;\sech(q).
\end{equation}
Let $\lambda=i\omega$ with $\omega>0$. Then $\Delta_s(i\omega)=0$ is equivalent to
\[ \lambda^2+2\xi\lambda+e^{-\lambda\tau}=-\frac{s\gamma\sqrt{A_1A_2}\,\sech(p)\;\sech(q)}{\lambda+\gamma}. \]
Substituting $\lambda=i\omega$ and separating real and imaginary parts yields
\begin{align}
\cos(\omega\tau)&=\omega^2-\frac{s\sqrt{A_1A_2}\,\sech(p)\;\sech(q)\,\gamma^2}{\gamma^2+\omega^2}:=X_s(\omega), \label{eq:filtered_hopf_cos}\\
\sin(\omega\tau)&=2\xi\omega-\frac{s\sqrt{A_1A_2}\,\sech(p)\;\sech(q)\,\gamma\omega}{\gamma^2+\omega^2}:=Y_s(\omega). \label{eq:filtered_hopf_sin}
\end{align}
Therefore, a Hopf bifurcation can occur only if there exist $\omega>0$ and $s\in\{1,-1\}$ satisfying
\[
X_s(\omega)^2+Y_s(\omega)^2=1.
\]
Consequently, we have $X_s(\omega)+iY_s(\omega)=e^{i\omega\tau}$, 
and hence $\omega\tau=\operatorname{Arg}\!\left(X_s(\omega)+iY_s(\omega)\right)+2n\pi$.
Therefore, for each such $\omega$, the corresponding critical delays are
\begin{equation}\label{eq:critical_tau}
	\tau_{s,n}=\frac{1}{\omega}\left[
\operatorname{Arg}\!\left(X_s(\omega)+iY_s(\omega)\right)+2n\pi\right],
\qquad n=0,1,2,\ldots,
\end{equation}
where the branch is chosen so that $\tau_{s,n}\ge 0$.

Candidate frequencies can be obtained algebraically. With $X_s$ and $Y_s$ as in~\eqref{eq:filtered_hopf_cos}--\eqref{eq:filtered_hopf_sin}, we have $X_s^2+Y_s^2-1=\mathcal P_s(\omega^2)/(\gamma^2+\omega^2)$, where
\begin{equation}\label{eq:cubic_Ps}
 \mathcal P_s(y):=y^3+(\gamma^2+4\xi^2)y^2+\bigl[4\xi^2\gamma^2-1-2s\gamma K(\gamma+2\xi)\bigr]y+\gamma^2(K^2-1).
\end{equation}
Hence, the condition $X_s^2+Y_s^2=1$ is equivalent to $\mathcal P_s(y)=0$ with $y=\omega^2$. Only positive real roots are relevant, and each of them generates the delay sequence~\eqref{eq:critical_tau}.

The transversality condition with respect to $\tau$ is obtained by differentiating $\Delta_s(\lambda)=0$  with respect to $\tau$. This gives
\begin{equation}\label{eq:dlambda_dtau}
\frac{d\lambda}{d\tau}=\frac{(\lambda+\gamma)\lambda e^{-\lambda\tau}}{\lambda^2+2\xi\lambda+e^{-\lambda\tau}+(\lambda+\gamma)(2\lambda+2\xi-\tau e^{-\lambda\tau})}.
\end{equation}
Therefore, the Hopf crossing is transversal whenever
\begin{equation}\label{eq:transversality_condition}
	\operatorname{Re}\left[\frac{(\lambda+\gamma)\lambda e^{-\lambda\tau}}{\lambda^2+2\xi\lambda+e^{-\lambda\tau}+(\lambda+\gamma)(2\lambda+2\xi-\tau e^{-\lambda\tau})}\right]_{\lambda=i\omega}\ne 0.
\end{equation}
\begin{theorem}\label{thm:hopf}
Let $E^*$ be an equilibrium of equation~\eqref{main_model_gamma_weak}. Suppose that, for some $s\in\{1,-1\}$, there exists $\omega>0$ satisfying equations~\eqref{eq:filtered_hopf_cos} and~\eqref{eq:filtered_hopf_sin} with the corresponding  $\tau_{s,0}$ in~\eqref{eq:critical_tau}. If $\lambda=\pm i\omega$ are simple characteristic roots, no other characteristic root lies on the imaginary axis, and the transversality condition~\eqref{eq:transversality_condition} holds, then equation~\eqref{main_model_gamma_weak} undergoes a Hopf bifurcation from $E^*$.
\end{theorem}

The next result makes Theorem~\ref{thm:hopf} global in $\tau$ when $K<1$.

\begin{proposition}\label{prop:chart}
Let $E^*$ be an equilibrium of~\eqref{main_model_gamma_weak} with $K=\sqrt{A_1A_2}\sech(p)\;\sech(q)<1$ and $K<\mathcal H(\xi,\gamma)$. Then, for each $s\in\{1,-1\}$, the cubic $\mathcal P_s$ in~\eqref{eq:cubic_Ps} has exactly one positive root $y_s$. This root is simple, and $\mathcal P_s'(y_s)>0$. With $\omega_s=\sqrt{y_s}$, the crossing at every critical delay $\tau_{s,n}$ in~\eqref{eq:critical_tau} is from left to right. Consequently, $E^*$ is locally asymptotically stable for $0\le\tau<\tau_c:=\min\{\tau_{+1,0},\tau_{-1,0}\}$ and unstable for $\tau>\tau_c$. 
If $\tau$ is not a critical delay, the number of characteristic roots with positive real part equals $2\bigl(N_{+1}(\tau)+N_{-1}(\tau)\bigr)$, where $N_s(\tau)=0$ for $\tau<\tau_{s,0}$ and $N_s(\tau)=1+\bigl\lfloor \omega_s(\tau-\tau_{s,0})/(2\pi)\bigr\rfloor$ for $\tau>\tau_{s,0}$.
\end{proposition}
\begin{proof}
The coefficients of $\mathcal P_s$ are $1$, $\gamma^2+4\xi^2>0$, a real number, and $\gamma^2(K^2-1)<0$. Their signs change exactly once. By Descartes' rule, $\mathcal P_s$ has exactly one positive root counted with multiplicity. The root is therefore simple, and $\mathcal P_s'(y_s)>0$ because $\mathcal P_s(0)<0$. Write $\Delta_s=U_s+V\,e^{-\lambda\tau}$ with $U_s(\lambda)=(\lambda+\gamma)(\lambda^2+2\xi\lambda)+s\gamma K$ and $V(\lambda)=\lambda+\gamma$. Then $-U_s(i\omega)/V(i\omega)=X_s(\omega)-iY_s(\omega)$, with $X_s,Y_s$ from~\eqref{eq:filtered_hopf_cos}--\eqref{eq:filtered_hopf_sin}. The identity $X_s^2+Y_s^2-1=\mathcal P_s(\omega^2)/(\gamma^2+\omega^2)$ following~\eqref{eq:critical_tau} therefore gives $|U_s(i\omega)|^2-|V(i\omega)|^2=\mathcal P_s(\omega^2)$. By~\cite{CvdD86}, $\operatorname{sign}\operatorname{Re}(\lambda'(\tau_{s,n}))=\operatorname{sign}\mathcal P_s'(\omega_s^2)>0$. Since $\Delta_s(0)=\gamma(1+sK)>0$, no root crosses at $\lambda=0$. At $\tau=0$ all roots lie in the left half-plane by Theorem~\ref{thm:local_stability}. Since $\Delta_s$ is of retarded type, the roots that appear for small $\tau>0$ come from $\operatorname{Re}(\lambda)  =-\infty$~\cite{HVL93}, and for $\tau>0$ roots can enter the right half-plane only through $\pm i\omega_s$ at the delays $\tau_{s,n}$. None can return. Finally, since $\omega_s$ is the only crossing frequency of $\Delta_s$, \eqref{eq:critical_tau} gives $\tau_{s,n}=\tau_{s,0}+2n\pi/\omega_s$. For $\tau>\tau_{s,0}$, the number of indices $n\ge0$ with $\tau_{s,n}<\tau$ is therefore $1+\lfloor\omega_s(\tau-\tau_{s,0})/(2\pi)\rfloor=N_s(\tau)$. Each of these crossings adds the pair $\pm i\omega_s$ to the right half-plane, which proves the count.
\end{proof}

Proposition~\ref{prop:chart} applies to $E_0$ whenever $A_1A_2<1$ and $\sqrt{A_1A_2}<\mathcal H$, and to $E_\pm$ whenever $K<\mathcal H$. For $A_1A_2>1$, $E_0$ is unstable for every $\tau$ by Theorem~\ref{thm:unstable}.

\subsection{Transfer function of the exponential filter}
\label{subsec:transfer}

The auxiliary variables $x_5$ and $x_6$ satisfy
\[
\dot{x}_5=\gamma(x_2-x_5),\qquad \dot{x}_6=\gamma(x_1-x_6),\qquad \gamma>0.
\]
Taking the Laplace transform $\mathscr L$ with zero initial conditions gives
\begin{equation}\label{eq:transfer_function}
F(\lambda):=\frac{\mathscr L\{x_5\}(\lambda)}{\mathscr L\{x_2\}(\lambda)}=\frac{\mathscr L\{x_6\}(\lambda)}{\mathscr L\{x_1\}(\lambda)}=\frac{\gamma}{\lambda+\gamma}=\hat G(\lambda),
\end{equation}
which is the Laplace transform $\hat G$ of the weak kernel $g(s)=\gamma e^{-\gamma s}$. Thus, the chain variables are the neuron positions passed through a first-order filter. We write $P(\lambda,\tau)=\lambda^2+2\xi\lambda+e^{-\lambda\tau}$ for the characteristic function of a single neuron without coupling.
 
\begin{proposition}\label{prop:filter-form}
\begin{enumerate}[label=\textup{(\roman*)}]
\item For $\lambda\ne-\gamma$, we have
\begin{equation}\label{eq:filter-form}
\Delta_s(\lambda)=(\lambda+\gamma)\bigl[P(\lambda,\tau)+sK\,F(\lambda)\bigr],
\end{equation}
and $\Delta_s(-\gamma)=s\gamma K\ne0$. Hence, the roots of $\Delta_s$ are exactly the roots of $P+sKF$. At $E_0$, this is the general-kernel equation~\eqref{eqs2} with $\hat G=F$ and $A=K$.
\item The number $\lambda=i\omega$, $\omega>0$, is a root of $\Delta_s$ if and only if $P(i\omega,\tau)=-sK\,F(i\omega)$. The real and imaginary parts of this identity are~\eqref{eq:filtered_hopf_cos} and~\eqref{eq:filtered_hopf_sin}, and the condition $X_s^2+Y_s^2=1$ is equivalent to $\bigl|i\omega(i\omega+2\xi)+sK\,F(i\omega)\bigr|=1$.
\end{enumerate}
\end{proposition}
\begin{proof}
(i) follows from $(\lambda+\gamma)F(\lambda)=\gamma$. (ii) We have
\[
F(i\omega)=\frac{\gamma^2}{\gamma^2+\omega^2}-i\frac{\gamma\omega}{\gamma^2+\omega^2},\qquad
P(i\omega,\tau)=-\omega^2+2i\xi\omega+\cos(\omega\tau)-i\sin(\omega\tau).
\]
Separating the real and imaginary parts of $P(i\omega,\tau)=-sKF(i\omega)$ gives the relations~\eqref{eq:filtered_hopf_cos}--\eqref{eq:filtered_hopf_sin} derived above. Finally, $e^{-i\omega\tau}=-\bigl[i\omega(i\omega+2\xi)+sKF(i\omega)\bigr]$ has modulus one.
\end{proof}
 
Proposition~\ref{prop:filter-form} shows the characteristic equation as the uncoupled neuron $P$ plus the coupling $sK$ seen through the filter $F$. On the imaginary axis, we write
\begin{equation*}
F(i\omega)=|F(i\omega)|\,e^{-i\omega\tau_{\rm eff}(\omega)},\qquad
|F(i\omega)|=\frac{\gamma}{\sqrt{\gamma^2+\omega^2}},\qquad
\tau_{\rm eff}(\omega)=\frac1\omega\arctan\!\left(\frac{\omega}{\gamma}\right),\qquad \omega>0.
\end{equation*}
A harmonic of frequency $\omega$ is therefore transmitted with the effective coupling $K|F(i\omega)|<K$ and with the additional delay $\tau_{\rm eff}(\omega)$. The gain decreases from $1$ to $0$ as $\omega$ increases, and the phase lag $\omega\tau_{\rm eff}(\omega)=\arctan(\omega/\gamma)$ lies in $(0,\pi/2)$. Thus, the exponential filter acts as a first-order low-pass filter.
 
\begin{remark}\label{rem:effective-delay}
\begin{enumerate}[label=\textup{(\alph*)}]
\item Since $\arctan x<x$ for $x>0$ and $\arctan(x)/x$ is decreasing, the effective delay satisfies $0<\tau_{\rm eff}(\omega)<\gavg=1/\gamma$. It decreases in $\omega$, and $\tau_{\rm eff}(\omega)\to\gavg$ as $\omega\to0$. Slow oscillations are delayed by the mean delay of the kernel, whereas fast oscillations are attenuated and delayed less.
\item $F(0)=1$. The filter changes neither the equilibria nor the zero-root condition $K=1$ of Theorem~\ref{lem2}. The static gain and the zero-root condition are therefore independent of $\gamma$, whereas all other characteristic roots, real or complex, depend on $\gamma$ through $F(\lambda)$.
\item For fixed $\lambda$, $F(\lambda)\to1$ as $\gamma\to\infty$. Then $x_5\approx x_2$ and $x_6\approx x_1$, and~\eqref{eq:filter-form} tends to $P+sK=0$, the model with instantaneous nonlinear coupling. Its crossing frequencies solve $\omega^4+(4\xi^2-2sK)\omega^2+K^2-1=0$. For fixed $\lambda\ne0$, $F(\lambda)\to0$ as $\gamma\to0$, and~\eqref{eq:filter-form} tends to $P=0$. The oscillatory modes then decouple, and each neuron behaves as the single oscillator $x''+2\xi x'+x(t-\tau)=0$. This limit is not uniform near $\lambda=0$. For $K>1$, the factor $\Delta_{-1}$ has a positive real root $\lambda$ with $\lambda/\gamma\to K-1$ as $\gamma\to0$ at fixed $\tau$, because $P(\lambda,\tau)\to1$ as $\lambda\to0$ and $1-K\gamma/(\lambda+\gamma)=0$ gives $\lambda=\gamma(K-1)$. A constant input, with a matching prehistory, passes through the filter at full strength for every $\gamma$.
\end{enumerate}
\end{remark}

\subsection{Uncoupled neuron and boundedness of solutions}
\label{subsec:tauP}
The factor $P(\lambda,\tau)=\lambda^2+2\xi\lambda+e^{-\lambda\tau}$ of Subsection~\ref{subsec:transfer} describes a single neuron without coupling. Let $w_\tau$ denote the fundamental solution of $w''+2\xi w'+w(t-\tau)=0$, that is, $w_\tau=0$ on $[-\tau,0)$, $w_\tau(0)=0$ and $w_\tau'(0)=1$.

\begin{lemma}\label{lem:tauP}
Let $\xi>0$, and define
\[
\omega_P^2=\sqrt{1+4\xi^4}-2\xi^2,\qquad \tau_P=\frac{\arccos(\omega_P^2)}{\omega_P}.
\]
\begin{enumerate}[label=\textup{(\roman*)}]
\item All roots of $P(\cdot,\tau)$ have negative real part if and only if $0\le\tau<\tau_P$.
\item If $0\le\tau<\tau_P$, then $w_\tau\in L^1(0,\infty)$, and every solution of~\eqref{main_model_gamma_weak} satisfies
\[
\limsup_{t\to\infty}|x_1(t)|\le A_2\|w_\tau\|_{L^1},\qquad \limsup_{t\to\infty}|x_2(t)|\le A_1\|w_\tau\|_{L^1}.
\]
\end{enumerate}
\end{lemma}
\begin{proof}
(i) At $\tau=0$ both roots of $\lambda^2+2\xi\lambda+1$ have negative real part, and $P(0,\tau)=1\ne0$. The equation $P(i\omega,\tau)=0$ with $\omega>0$ is equivalent to $\cos(\omega\tau)=\omega^2$ and $\sin(\omega\tau)=2\xi\omega$. Hence, $\omega^4+4\xi^2\omega^2-1=0$, whose only positive root is $\omega_P^2$. Since $0<\omega_P^2<1$ and $\sin(\omega_P\tau)>0$, the crossing delays are $\tau_P+2n\pi/\omega_P$, $n\ge0$. Writing $P=U+Ve^{-\lambda\tau}$ with $U=\lambda^2+2\xi\lambda$ and $V=1$, we have $|U(i\omega)|^2-|V(i\omega)|^2=\omega^4+4\xi^2\omega^2-1$. Its derivative with respect to $\omega$ is positive at $\omega_P$. By~\cite{CvdD86}, every crossing is therefore from left to right, which proves~(i).

(ii) The first and third equations of~\eqref{main_model_gamma_weak} give $x_1''+2\xi x_1'+x_1(t-\tau)=f(t)$ with $f=A_2\tanh(x_5)$ and $|f|<A_2$. By the variation-of-constants formula~\cite{HVL93}, $x_1(t)=y(t)+\int_0^tw_\tau(t-r)f(r)\,dr$, where $y$ solves the homogeneous equation with the same initial data. By~(i), $y$ and $w_\tau$ decay exponentially, and the bound follows. The argument for $x_2$ is the same.
\end{proof}

\section{Direction and stability of Hopf bifurcation}
\label{sec:3}

This section derives the local Hopf normal form for the weak gamma-kernel
model~\eqref{main_model_gamma_weak}. The calculation determines the direction,
amplitude and period of the bifurcating solutions  \cite{H81,orosz2004}. It applies to the origin
and to either nonzero equilibrium. The delay is the bifurcation parameter;
all other parameters are fixed unless explicitly stated otherwise.  

\subsection{Local expansion and adjoint normalization}
\label{subsec:nf-setup}

Define  
\begin{equation}\label{eq:nf-derivative-coefficients}
\begin{aligned}
 a_1&=A_1\sech^2p,&a_2&=A_2\sech^2q,&K&=\sqrt{a_1a_2},\\
 b_1&=-2a_1\tanh p,&b_2&=-2a_2\tanh q,\\
 d_1&=a_1(6\tanh^2p-2),&d_2&=a_2(6\tanh^2q-2).
\end{aligned}
\end{equation}
Thus, $a_2$ and $a_1$ are the coefficients of $u_5$ and $u_6$ in the linearization~\eqref{eq:linearized_filtered_system}, and
$K=\sqrt{A_1A_2}\,\sech(p)\,\sech(q)$ is the coupling constant appearing in~\eqref{eq:Delta_s}.
Consequently, the two nonlinear terms expand as
\begin{equation*}
\begin{aligned}
 A_2[\tanh(q+u_5)-\tanh q]
 &=a_2u_5+\tfrac12b_2u_5^2+\tfrac16d_2u_5^3+O(u_5^4),\\
 A_1[\tanh(p+u_6)-\tanh p]
 &=a_1u_6+\tfrac12b_1u_6^2+\tfrac16d_1u_6^3+O(u_6^4).
\end{aligned}
\end{equation*}
Adding these higher-order terms to the linearization~\eqref{eq:linearized_filtered_system}, the shifted system takes the form
\begin{equation}\label{eq:nf-expansion}
 \dot u(t)=\mathbf L_0u(t)+\mathbf L_1u(t-\tau)
       +\tfrac12B(u(t),u(t))+\tfrac16C(u(t),u(t),u(t))
       +O(\|u(t)\|^4),
\end{equation}
where
\begin{equation*}
 \mathbf L_0=\begin{pmatrix}
 0&0&1&0&0&0\\0&0&0&1&0&0\\
 0&0&-2\xi&0&a_2&0\\0&0&0&-2\xi&0&a_1\\
 0&\gamma&0&0&-\gamma&0\\\gamma&0&0&0&0&-\gamma
 \end{pmatrix},\qquad
 \mathbf L_1=\begin{pmatrix}
 0&0&0&0&0&0\\0&0&0&0&0&0\\
 -1&0&0&0&0&0\\0&-1&0&0&0&0\\
 0&0&0&0&0&0\\0&0&0&0&0&0
 \end{pmatrix}.
\end{equation*}
For complex vectors $v,w,r\in\mathbb C^6$, the complex-linear extensions of the symmetric real multilinear derivatives are
\begin{equation*}
 B(v,w)=(0,0,b_2v_5w_5,b_1v_6w_6,0,0)^{\mathsf T},
\end{equation*}
\begin{equation*}
 C(v,w,r)=(0,0,d_2v_5w_5r_5,d_1v_6w_6r_6,0,0)^{\mathsf T}.
\end{equation*}
At the origin, we have
\begin{equation*}
 a_j=A_j,\qquad b_j=0,\qquad d_j=-2A_j.
\end{equation*}
The nonlinearities therefore begin with $-A_2u_5^3/3$ and $-A_1u_6^3/3$, and the next terms have degree five. At a nonzero equilibrium the quadratic derivatives generally do not vanish.

The characteristic matrix of the linear part of~\eqref{eq:nf-expansion} is
\begin{equation*}
 D(\lambda,\tau)=\lambda I-\mathbf L_0-e^{-\lambda\tau}\mathbf L_1.
\end{equation*}
Substitution of $u(t)=ve^{\lambda t}$ gives $D(\lambda,\tau)v=0$. Recall $P(\lambda,\tau)$ and the transfer function $F(\lambda)=\gamma/(\gamma+\lambda)$ of the exponential filter from Subsection~\ref{subsec:transfer}. Eliminating the velocity and filter components gives
\begin{equation*}
 \begin{pmatrix}P&-a_2F\\-a_1F&P\end{pmatrix}
 \begin{pmatrix}v_1\\v_2\end{pmatrix}=0.
\end{equation*}
It follows that
\begin{equation*}
 \det D(\lambda,\tau)=\Delta_+(\lambda,\tau)\Delta_-(\lambda,\tau),
\end{equation*}
where $\Delta_s(\lambda,\tau)=(\lambda+\gamma)P(\lambda,\tau)+s\gamma K$, $s\in\{1,-1\}$, is the factor~\eqref{eq:Delta_s} with its dependence on $\tau$ displayed.
Although the elimination used $\lambda\ne-\gamma$, the determinant
identity extends to that point. Indeed,
$\det D(-\gamma,\tau)=-\gamma^2K^2\ne0$, so no characteristic root
has been lost.

Let $\tau^*=\tau_{s,n}>0$ be one of the critical delays~\eqref{eq:critical_tau}, and let $\omega>0$ be the corresponding frequency, so that $\Delta_s(i\omega,\tau^*)=0$. The Hopf calculation requires
\begin{enumerate}[label=\textup{(${\mathbf{H}}_{\arabic*}$)}]
 \item The roots $\pm i\omega$ of the full characteristic determinant are simple;
 \item No other characteristic root lies on the imaginary axis;
 \item $\sigma=\operatorname{Re}(\lambda'(\tau^*))  \ne0$, that is, the transversality condition~\eqref{eq:transversality_condition} holds;
 \item The cubic coefficient $c$ in~\eqref{eq:nf-c} satisfies $\operatorname{Re}(c) \ne0$.
\end{enumerate}
Notice that hypotheses ${\mathbf{H}}_{1}$--${\mathbf{H}}_{3}$ are those of Theorem~\ref{thm:hopf}; ${\mathbf{H}}_{2}$ also ensures that the center manifold is two-dimensional, and ${\mathbf{H}}_{4}$ is needed for the nondegeneracy of the bifurcation.

The candidate frequencies are the positive roots of $\mathcal P_s(\omega^2)$ in~\eqref{eq:cubic_Ps}, and each of them generates the delay sequence~\eqref{eq:critical_tau}. Every candidate must still satisfy ${\mathbf{H}}_{1}$--${\mathbf{H}}_{4}$, and the first crossing of one factor need not be the first loss of stability of the full system. In the following, we write
\begin{equation*}
 \lambda_0=i\omega,\qquad D(\lambda)=D(\lambda,\tau^*),\qquad
 D'(\lambda)=I+\tau^*e^{-\lambda\tau^*}\mathbf L_1,\qquad
 F=F(i\omega).
\end{equation*}
Choose $v_1=1$. The four rows of $D(\lambda_0)v=0$ give
\begin{equation*}
 v_3=\lambda_0v_1,\qquad v_4=\lambda_0v_2,\qquad
 v_5=Fv_2,\qquad v_6=Fv_1.
\end{equation*}
Since $P(\lambda_0,\tau^*)=-sKF$, the third row implies
\begin{equation*}
 \rho:=v_2=-s\frac{K}{a_2}=-s\sqrt{\frac{a_1}{a_2}}.
\end{equation*}
The fourth row is consistent because $a_2\rho^2=a_1$. Therefore, we have
\begin{equation*} 
 v=(1,\rho,i\omega,i\omega\rho,F\rho,F)^{\mathsf T}.
\end{equation*}

\begin{remark}\label{rem:symmetry}
Let $A_1=A_2$. Since $\tanh$ is odd, the involutions $\mathcal S:(x_1,\dots,x_6)\mapsto(x_2,x_1,x_4,x_3,x_6,x_5)$ and $-\mathcal S$ map solutions of~\eqref{main_model_gamma_weak} to solutions. Their fixed-point sets are invariant: the in-phase subspace $V_+=\{x_1=x_2,\,x_3=x_4,\,x_5=x_6\}$, which contains $E_0$ and $E_\pm$, and the anti-phase subspace $V_-=\{x_2=-x_1,\,x_4=-x_3,\,x_6=-x_5\}$, which contains only $E_0$. By the form of $v$ above, the critical eigenvector at $E_0$ lies in $V_-$ for $s=+1$ and in $V_+$ for $s=-1$ ($\rho=-s$). At $E_\pm$ the eigenvector for $s=-1$ lies in $V_+$. Placing a perturbation in $V_\pm$ therefore isolates one branch, even when the other branch is already unstable.
\end{remark}

The discrete delay makes the phase space infinite dimensional. At the critical delay we use $\mathcal C=C([-\tau^*,0],\mathbb R^6)$ and $u_t(\theta)=u(t+\theta)$, $-\tau^*\le\theta\le0$.
The linear functional is
\[
 \mathcal L\phi=\mathbf L_0\phi(0)+\mathbf L_1\phi(-\tau^*).
\]
On the history space, the linear generator is
\[
 (\mathcal A\phi)(\theta)=\phi'(\theta),\qquad
 \mathcal D(\mathcal A)=\{\phi\in C^1:\phi'(0)=\mathcal L\phi\}.
\]
Its critical eigenfunction is
\[
 \Phi(\theta)=ve^{i\omega\theta},\qquad -\tau^*\le\theta\le0.
\]
Choose a left row satisfying
\[
 \ell^{\mathsf T}D(i\omega)=0,\qquad
 \ell^{\mathsf T}D'(i\omega)v=1.
\]
The adjoint row function is
$\Psi(\varsigma)=\ell^{\mathsf T}e^{-i\omega\varsigma}$ for
$0\le\varsigma\le\tau^*$. 
Its pairing with a history $\phi\in\mathcal C$ is
\begin{equation}\label{eq:nf-pairing}
 \langle\Psi,\phi\rangle=\ell^{\mathsf T}\phi(0) +\int_{-\tau^*}^{0}\ell^{\mathsf T}e^{-i\omega(\theta+\tau^*)} \mathbf L_1\phi(\theta)\,d\theta.
\end{equation}
Substitution of $\Phi$ gives
\[
\langle\Psi,\Phi\rangle
 =\ell^{\mathsf T}[I+\tau^*e^{-i\omega\tau^*}\mathbf L_1]v
 =\ell^{\mathsf T}D'(i\omega)v=1.
\]
The cross-pairing vanishes because
\begin{equation*}
 \langle\Psi,\bar\Phi\rangle=\frac{\ell^{\mathsf T}[D(i\omega)-D(-i\omega)]\bar v}{2i\omega}=0.
\end{equation*}
Indeed, $D(-i\omega)\bar v=0$ and $\ell^{\mathsf T}D(i\omega)=0$. The Euclidean normalization $\ell^{\mathsf T}v=1$ would omit the delay contribution $\tau^*e^{-i\omega\tau^*}\ell^{\mathsf T}\mathbf L_1v$ and is generally incorrect.
The unnormalized left vector can be written 
\begin{equation*}
 \widetilde\ell^{\mathsf T}=\left(\lambda_0+2\xi,\frac{\lambda_0+2\xi}{\rho},1,\frac1\rho,\frac{a_2}{\gamma+\lambda_0},\frac{a_1}{\rho(\gamma+\lambda_0)}\right).
\end{equation*}
To derive it, set $\widetilde\ell_3=1$. Columns three and four of
$\widetilde\ell^{\mathsf T}D=0$ determine the first two components;
columns five and six determine the filter components. The remaining
columns give $\widetilde\ell_4=1/\rho$ and the characteristic equation.
Using $a_2\rho=a_1/\rho=-sK$ and
$\widetilde\ell^{\mathsf T}\mathbf L_1v=-2$, the normalization denominator is
\begin{equation}\label{eq:nf-N}
\begin{aligned}
 \mathcal N&=\widetilde\ell^{\mathsf T}D'(\lambda_0)v\\
 &=2\left[2\lambda_0+2\xi-\tau^*e^{-\lambda_0\tau^*}
                  -\frac{s\gamma K}{(\gamma+\lambda_0)^2}\right]
 =\frac{2\partial_\lambda\Delta_s(\lambda_0,\tau^*)}{\gamma+\lambda_0}.
\end{aligned}
\end{equation}
Simplicity implies $\mathcal N\ne0$, and hence
\begin{equation*}
 \ell^{\mathsf T}=\frac{\widetilde\ell^{\mathsf T}}{\mathcal N},\qquad
 \ell_3=\frac1{\mathcal N},\qquad\ell_4=\frac1{\rho\mathcal N}.
\end{equation*}
The simple root has a smooth continuation
\begin{equation*}
 \lambda(\tau)=i\omega+\lambda'_*\delta+O(\delta^2),\qquad
 \delta=\tau-\tau^*,\qquad\lambda'_*=\sigma+i\nu.
\end{equation*}
Differentiate $D(\lambda(\tau),\tau)v(\tau)=0$ and multiply by
$\ell^{\mathsf T}$. The term involving $v'$ vanishes. Since
$D_\tau(\lambda,\tau)=\lambda e^{-\lambda\tau}\mathbf L_1$, normalization gives
\begin{equation*}
 \lambda'_*
 =-\ell^{\mathsf T}D_\tau(\lambda_0,\tau^*)v
 =-\lambda_0e^{-\lambda_0\tau^*}\ell^{\mathsf T}\mathbf L_1v
 =\frac{2\lambda_0e^{-\lambda_0\tau^*}}{\mathcal N}.
\end{equation*}
The real part $\sigma$ is the crossing speed. The imaginary part $\nu$ contributes to the period variation.

\subsection{Center-manifold reduction and the cubic coefficient}
\label{subsec:nf-center}

The spectral assumptions give a local two-dimensional real center
manifold. The reduction is carried out in the original time $t$ at $\tau=\tau^*$. Statements that depend on the parameter are converted to the rescaled time $\widehat t=t/\tau$, which fixes the history interval, at the end of Subsection~\ref{subsec:nf-direction}.

At $\tau=\tau^*$, we have
\begin{equation*}
 u_t(\theta)=z\Phi(\theta)+\bar z\bar\Phi(\theta)+\tfrac12H_{20}(\theta)z^2+H_{11}(\theta)z\bar z+\tfrac12\bar H_{20}(\theta)\bar z^2+O(|z|^3).
\end{equation*}
A quadratic monomial $z^j\bar z^k$ in the $z$ equation has homological denominator $(j-k-1)i\omega$. For $(j,k)=(2,0),(1,1),(0,2)$ these denominators are $i\omega,-i\omega,-3i\omega$, respectively. All are nonzero, so a near-identity change removes all quadratic terms. After also removing nonresonant cubic terms, the equation becomes
\begin{equation*}
 \dot z=i\omega z+\tfrac12G_{21}z^2\bar z+O(|z|^4),\qquad c=\tfrac12G_{21}.
\end{equation*}
This normal-form coordinate $z$ need not equal the linear spectral projection of a nonlinear history. Thus the $H_{jk}$ are not required to have zero adjoint projection. Projected coordinates are treated separately below.

For $-\tau^*<\theta<0$, histories satisfy $\partial_tu_t=\partial_\theta u_t$. Comparing quadratic monomials gives $H'_{20}=2i\omega H_{20}$ and $H'_{11}=0$. Writing $h_{20}=H_{20}(0)$ and $h_{11}=H_{11}(0)$, we obtain
\begin{equation*}
 H_{20}(\theta)=e^{2i\omega\theta}h_{20},\qquad H_{11}(\theta)=h_{11}.
\end{equation*}
At $\theta=0$, the coefficient of $z^2$ in the derivative of the
embedding is $i\omega h_{20}$. The right-hand side contributes
$\tfrac12\mathbf L_0h_{20}+\tfrac12\mathbf L_1e^{-2i\omega\tau^*}h_{20}
+\tfrac12B(v,v)$; multiplying by two yields $D(2i\omega)h_{20}=B(v,v)$.
The derivative coefficient of $z\bar z$ is zero. Its right-hand side
coefficient is $(\mathbf L_0+\mathbf L_1)h_{11}+B(v,\bar v)$, so
$D(0)h_{11}=B(v,\bar v)$. Zero and $2i\omega$ are excluded from the
spectrum. Therefore, we get
\begin{equation}\label{eq:nf-h}
 h_{20}=D(2i\omega)^{-1}B(v,v),\qquad
 h_{11}=D(0)^{-1}B(v,\bar v).
\end{equation}
The second expression has no extra minus sign because
$D(0)=-(\mathbf L_0+\mathbf L_1)$. Both $D(0)$ and $B(v,\bar v)$ are real, so
$h_{11}$ is real.

The vectors in~\eqref{eq:nf-h} can be written componentwise. For $\kappa\ne-\gamma$, write $F_\kappa=F(\kappa)$, $P_\kappa=P(\kappa,\tau^*)$ and $Q_\kappa=P_\kappa^2-K^2F_\kappa^2$, assume $Q_\kappa\ne0$, and consider
\begin{equation*}
 D(\kappa)h=(0,0,R_3,R_4,0,0)^{\mathsf T}.
\end{equation*}
The first, second, fifth and sixth rows imply
\begin{equation*}
 h_3=\kappa h_1,\quad h_4=\kappa h_2,\quad h_5=F_\kappa h_2,\quad h_6=F_\kappa h_1.
\end{equation*}
The remaining rows reduce to $P_\kappa h_1-a_2F_\kappa h_2=R_3$ and $P_\kappa h_2-a_1F_\kappa h_1=R_4$. Thus, we obtain 
\begin{equation*}
 h_1=\frac{P_\kappa R_3+a_2F_\kappa R_4}{Q_\kappa},\qquad h_2=\frac{a_1F_\kappa R_3+P_\kappa R_4}{Q_\kappa}.
\end{equation*}
All denominators are nonzero at $\kappa=0,2i\omega$ under the stated Hopf assumptions. In this model the two forcings are
\begin{equation*}
\begin{aligned}
 B(v,v)&=F^2(0,0,b_2\rho^2,b_1,0,0)^{\mathsf T},\\
 B(v,\bar v)&=|F|^2(0,0,b_2\rho^2,b_1,0,0)^{\mathsf T}.
\end{aligned}
\end{equation*}
Write $F_2=F_{2i\omega}$, $P_2=P_{2i\omega}$ and $Q_2=Q_{2i\omega}$. Then, we have 
\begin{equation}\label{eq:nf-h20-explicit}
\begin{aligned}
 h_{20,1}&=F^2\frac{P_2b_2\rho^2+a_2F_2b_1}{Q_2},&
 h_{20,2}&=F^2\frac{a_1F_2b_2\rho^2+P_2b_1}{Q_2},\\
 h_{20,3}&=2i\omega h_{20,1},&h_{20,4}&=2i\omega h_{20,2},\\
 h_{20,5}&=F_2h_{20,2},&h_{20,6}&=F_2h_{20,1}.
\end{aligned}
\end{equation}
Since $P_0=F_0=1$ and $Q_0=1-K^2$, the zero-harmonic correction is
\begin{equation}\label{eq:nf-h11-explicit}
\begin{aligned}
 h_{11,1}&=|F|^2\frac{b_2\rho^2+a_2b_1}{1-K^2},&
 h_{11,2}&=|F|^2\frac{a_1b_2\rho^2+b_1}{1-K^2},\\
 h_{11,3}&=h_{11,4}=0,&
 h_{11,5}&=h_{11,2},\quad h_{11,6}=h_{11,1}.
\end{aligned}
\end{equation}
The vector $h_{11}$ gives the leading mean displacement and $h_{20}$ gives the second harmonic. Both vanish at the origin because $B=0$.

Retain $H_{21}(\theta)z^2\bar z/2$ in the history embedding and $G_{21}z^2\bar z/2$ in the reduced equation. The nonlinear coefficient of $z^2\bar z$ in~\eqref{eq:nf-expansion}, multiplied by two, is
\begin{equation*}
 R_{21}=C(v,v,\bar v)+B(\bar v,h_{20})+2B(v,h_{11}).
\end{equation*}
The factors follow directly from expansion. In $C(u,u,u)/6$, there are three placements of the conjugate argument, giving $C(v,v,\bar v)/2$. In $B(u,u)/2$, interaction of $\bar v\bar z$ with $h_{20}z^2/2$ gives $B(\bar v,h_{20})/2$, whereas interaction of $vz$ with $h_{11}z\bar z$ gives $B(v,h_{11})$. The interior history equation at this resonance is $H'_{21}(\theta)=i\omega H_{21}(\theta)+G_{21}\Phi(\theta)$. Solving with $h_{21}=H_{21}(0)$ gives
\begin{equation*}
 H_{21}(\theta)=e^{i\omega\theta}(h_{21}+\theta G_{21}v).
\end{equation*}
Thus, $H_{21}(-\tau^*)=e^{-i\omega\tau^*}(h_{21}-\tau^*G_{21}v)$. The endpoint coefficient equation is
\[
 i\omega h_{21}+G_{21}v=\mathbf L_0h_{21}+\mathbf L_1e^{-i\omega\tau^*}(h_{21}-\tau^*G_{21}v)+R_{21}.
\]
Rearranging gives the homological equation
\begin{equation*}
 D(i\omega)h_{21}=R_{21}-G_{21}D'(i\omega)v.
\end{equation*}
The matrix is singular. Multiplication by the normalized left row gives the Fredholm solvability condition $0=\ell^{\mathsf T}R_{21}-G_{21}$. Consequently, we have
\begin{equation}\label{eq:nf-c}
 c=\tfrac12\ell^{\mathsf T}[C(v,v,\bar v)+B(\bar v,h_{20})+2B(v,h_{11})].
\end{equation}

The vector $h_{21}$ is not needed for $c$, but it gives the cubic correction of the history embedding at $\tau^*$. Since $v_1=1$, the gauge $h_{21,1}=0$ removes the freedom to add a multiple of $v$. It can be imposed through
\begin{equation*}
 \begin{pmatrix}D(i\omega)&D'(i\omega)v\\e_1^{\mathsf T}&0\end{pmatrix}\begin{pmatrix}h_{21}\\G_{21}\end{pmatrix}=\begin{pmatrix}R_{21}\\0\end{pmatrix},\qquad e_1=(1,0,0,0,0,0)^{\mathsf T}.
\end{equation*}
This bordered matrix is nonsingular under the simplicity assumption. For the nonresonant third harmonic, we have
\begin{equation*}
 h_{30}=D(3i\omega)^{-1}[C(v,v,v)+3B(v,h_{20})],\qquad H_{30}(\theta)=e^{3i\omega\theta}h_{30}.
\end{equation*}

Only components three and four of $R_{21}$ are nonzero
\begin{equation}\label{eq:nf-R-components}
\begin{aligned}
 R_3&=d_2\rho^3|F|^2F
       +b_2(\rho\bar Fh_{20,5}+2\rho Fh_{11,5}),\\
 R_4&=d_1|F|^2F+b_1(\bar Fh_{20,6}+2Fh_{11,6}).
\end{aligned}
\end{equation}
Using the explicit left vector, the coefficient reduces to
\[
 c=\frac{R_3+R_4/\rho}{2\mathcal N}.
\]
For interpretation, we write $c=c_{\rm direct}+c_{\rm quadratic}$, where
$c_{\rm direct}=\tfrac12\ell^{\mathsf T}C(v,v,\bar v)$ is the direct cubic
part of~\eqref{eq:nf-c} and $c_{\rm quadratic}$ collects the two
$B$-terms.

We next relate~\eqref{eq:nf-c} to the classical projected-coordinate
formulas. Define the linear spectral coordinate
$\zeta(t)=\langle\Psi,u_t\rangle$. It agrees with $z$ to first order but generally differs at quadratic order. Write
\begin{equation*}
 u_t(\theta)=\zeta\Phi(\theta)+\bar\zeta\bar\Phi(\theta)+W(\zeta,\bar\zeta,\theta),\qquad \langle\Psi,W\rangle=\langle\bar\Psi,W\rangle=0.
\end{equation*}
Differentiate~\eqref{eq:nf-pairing} along a solution. Integration by parts produces the boundary terms $\ell^{\mathsf T}e^{-i\omega\tau^*}\mathbf L_1u(t)-\ell^{\mathsf T}\mathbf L_1u(t-\tau^*)$ and $i\omega$ times the integral. The delayed term cancels its counterpart in $\ell^{\mathsf T}\dot u(t)$. The left eigenvector obeys $\ell^{\mathsf T}(\mathbf L_0+e^{-i\omega\tau^*}\mathbf L_1)=i\omega\ell^{\mathsf T}$. Therefore, the projected equation is 
\begin{equation*}
 \dot\zeta=i\omega\zeta+\ell^{\mathsf T}\left[\tfrac12B(u,u)+\tfrac16C(u,u,u)\right]+O(\|u\|^4),\qquad u=u(t).
\end{equation*}
Its Taylor expansion is
\begin{equation*}
\begin{split}
 \dot\zeta={}&i\omega\zeta+\tfrac12g_{20}\zeta^2+g_{11}\zeta\bar\zeta+\tfrac12g_{02}\bar\zeta^2+\tfrac12g_{21}\zeta^2\bar\zeta\\
 &+\text{other cubic and higher-order terms}.
\end{split}
\end{equation*}
Direct comparison gives
\begin{equation*}
 g_{20}=\ell^{\mathsf T}B(v,v),\qquad g_{11}=\ell^{\mathsf T}B(v,\bar v),\qquad g_{02}=\ell^{\mathsf T}B(\bar v,\bar v).
\end{equation*}
Introducing $J=(b_2\rho^2+b_1/\rho)/\mathcal N$, these coefficients become
\begin{equation*}
 g_{20}=JF^2,\qquad g_{11}=J|F|^2,\qquad g_{02}=J\bar F^2.
\end{equation*}
Notice that $g_{02}$ need not equal $\bar g_{20}$ because $J$ is complex. 

Expand $W=W_{20}\zeta^2/2+W_{11}\zeta\bar\zeta+\bar W_{20}\bar\zeta^2/2+O(|\zeta|^3)$. Coefficient comparison gives
\begin{equation*}
 W'_{20}=2i\omega W_{20}+g_{20}\Phi+\bar g_{02}\bar\Phi,\qquad W'_{11}=g_{11}\Phi+\bar g_{11}\bar\Phi.
\end{equation*}
Solving these equations and using the endpoint conditions yields
\begin{equation}\label{eq:nf-W-solutions}
\begin{aligned}
 W_{20}(\theta)&=e^{2i\omega\theta}h_{20}
   -\frac{g_{20}}{i\omega}ve^{i\omega\theta}
   -\frac{\bar g_{02}}{3i\omega}\bar ve^{-i\omega\theta},\\
 W_{11}(\theta)&=h_{11}
   +\frac{g_{11}}{i\omega}ve^{i\omega\theta}
   -\frac{\bar g_{11}}{i\omega}\bar ve^{-i\omega\theta}.
\end{aligned}
\end{equation}
The integration constants $h_{20}$ and $h_{11}$ are exactly the vectors
in~\eqref{eq:nf-h}.  Then the projected cubic coefficient is
\begin{equation}\label{eq:nf-g21}
 g_{21}=\ell^{\mathsf T}
 [C(v,v,\bar v)+B(\bar v,W_{20}(0))+2B(v,W_{11}(0))].
\end{equation}
The quadratic change of coordinates is
\begin{equation*} 
 \zeta=z+\frac{g_{20}}{2i\omega}z^2
       -\frac{g_{11}}{i\omega}z\bar z
       -\frac{g_{02}}{6i\omega}\bar z^2+O(|z|^3).
\end{equation*}
Then cubic comparison gives
\begin{equation}\label{eq:nf-hassard-c}
 c=\frac{g_{21}}2+
       \frac{i}{2\omega}\left(g_{20}g_{11}-2|g_{11}|^2
                                           -\frac{|g_{02}|^2}{3}\right).
\end{equation}
Equivalence with~\eqref{eq:nf-c} follows by substituting~\eqref{eq:nf-W-solutions} into~\eqref{eq:nf-g21}, which gives
\begin{equation*} 
 g_{21}=\ell^{\mathsf T}R_{21}
  +\frac{g_{20}g_{11}-2|g_{11}|^2-|g_{02}|^2/3}{i\omega}.
\end{equation*}
The additional term cancels the second term
in~\eqref{eq:nf-hassard-c}, leaving $c=\ell^{\mathsf T}R_{21}/2$.
Thus, both methods give the same complex coefficient when time,
eigenvector and factorial conventions agree.

The coefficient~\eqref{eq:nf-c} simplifies at the origin and at symmetric equilibria. At $E_0$, $B=0$, so $h_{20}=h_{11}=0$ and the projected quadratic coefficients vanish. Since $d_j=-2A_j$, the coefficient simplifies to
\begin{equation*}
 c=-\frac{|F|^2F}{\mathcal N}\left(A_2\rho^3+\frac{A_1}{\rho}\right)=-\frac{\rho(A_1+A_2)|F|^2F}{\mathcal N}.
\end{equation*}
Here $\rho=-s\sqrt{A_1/A_2}$. For equal gains $A_1=A_2=A$, this reduces to $c=2sA|F|^2F/\mathcal N$.

At fixed product $A_1A_2$, the origin has the same $K$, $\tau^*$, $\omega$, $F$, $\mathcal N$ and $\lambda'_*$ on a given branch. Changing the individual gains multiplies $c$ by the positive ratio of the values of $|\rho|(A_1+A_2)$. The criticality is therefore unchanged, although the amplitude of the first neuron changes.

Now suppose $A_1=A_2=A$ and $p=q$. Define
\begin{equation*}
 a=A\sech^2p,\quad b=-2a\tanh p,\quad d=a(6\tanh^2p-2),\quad K=a,\quad\rho=-s\in\{-1,1\}.
\end{equation*}
Both nonzero components of each quadratic forcing are equal because $\rho^2=1$. Thus, both quadratic responses have an in-phase spatial direction, regardless of the critical mode. Explicitly, we have
\begin{equation*}
\begin{aligned}
 h_{20,1}=h_{20,2}&=\frac{bF^2}{P_2-aF_2},& h_{20,5}=h_{20,6}&=\frac{bF_2F^2}{P_2-aF_2},\\
 h_{11,1}=h_{11,2}=h_{11,5}=h_{11,6}&=\frac{b|F|^2}{1-a},& h_{11,3}=h_{11,4}&=0.
\end{aligned}
\end{equation*}
Substituting into the cubic expression gives
\begin{equation*}
 c=\frac{\rho|F|^2F}{\mathcal N}\left[d+\frac{b^2F_2}{P_2-aF_2}+\frac{2b^2}{1-a}\right].
\end{equation*}
The terms in the bracket are complex, and their real parts have no fixed sign. The Hopf bifurcation at a nonzero equilibrium can therefore be subcritical or supercritical, and Section~\ref{sec:4} gives an example of each.
At an anti-phase Hopf point of a nonzero symmetric equilibrium, $\rho=-1$ and $b_1=b_2=b\ne0$, but $J=(b-b)/\mathcal N=0$. Therefore $g_{20}=g_{11}=g_{02}=0$ although $B$, $h_{20}$ and $h_{11}$ are nonzero, and $c_{\rm quadratic}\ne0$: the quadratic distortion of the center manifold feeds back into the resonant term even though all quadratic coefficients of the projected equation vanish, so it must be retained. The leading oscillation is anti-phase, but its mean and second harmonic are in-phase; the perturbation about a nonzero equilibrium does not obey $u_2=-u_1$ exactly. Under $(p,q)\mapsto(-p,-q)$, the $a_j$, $d_j$ and the characteristic matrix are unchanged, while $b_j$, $B$, $h_{20}$ and $h_{11}$ change sign, so each quadratic-feedback product is unchanged. Hence, $c(E_-)=c(E_+)$, and the two nonzero equilibria have the same local Hopf classification.

\subsection{Direction, stability, period and amplitude}
\label{subsec:nf-direction}

Restoring the parameter gives
\begin{equation*}
 \dot z=(i\omega+\lambda'_*\delta)z+c z|z|^2+O(|z|^4+|\delta||z|^2+\delta^2|z|).
\end{equation*}
Smooth changes remove the nonresonant quartic terms and the nonresonant parameter-dependent terms. The remainder can then be organized as $O(|z|^5+|\delta||z|^3+\delta^2|z|)$ without changing $c$. 
Write $z=re^{i\vartheta}$ and $c=c_R+ic_I$. The real and imaginary parts of $\dot z/z$ give the radial and angular equations
\begin{align}
 \dot r&=r(\sigma\delta+c_Rr^2)+O(r^5+|\delta|r^3+\delta^2r),\label{eq:nf-radial}\\
 \dot\vartheta&=\omega+\nu\delta+c_Ir^2+O(r^4+|\delta|r^2+\delta^2).\label{eq:nf-angular}
\end{align}
For a nonzero small periodic orbit, radial balance on the scale $\delta=O(r^2)$ yields $0=\sigma\delta+c_Rr^2+O(r^4)$. Since $\sigma\ne0$, we have 
\begin{equation}\label{eq:nf-direction}
 \delta=\mu_2r^2+O(r^4),\qquad
 \mu_2=-\frac{c_R}{\sigma},\qquad
 r^2=\frac{\delta}{\mu_2}+O(\delta^2).
\end{equation}
The branch exists on the side $\delta/\mu_2>0$. Thus, $\mu_2>0$ means larger delays and $\mu_2<0$ means smaller delays.

Relative to the unfolding variable $\sigma\delta$, $c_R<0$ gives a supercritical Hopf bifurcation: the small cycle attracts on the center manifold and lies on the side where the critical equilibrium pair is unstable. For $c_R>0$, the bifurcation is subcritical: the cycle repels on the center manifold and lies on the side where that pair is stable. The delay directions reverse when $\sigma$ reverses sign
\begin{center}\small
\begin{tabular}{ccccc}\toprule
$\sigma$&$c_R$&Cycle side&Center stability&Criticality\\\midrule
$>0$&$<0$&$\tau>\tau^*$&Attracting&Supercritical\\
$>0$&$>0$&$\tau<\tau^*$&Repelling&Subcritical\\
$<0$&$<0$&$\tau<\tau^*$&Attracting&Supercritical\\
$<0$&$>0$&$\tau>\tau^*$&Repelling&Subcritical\\\bottomrule
\end{tabular}
\end{center}

Let $r_*>0$ be the amplitude of the bifurcating orbit, so that $\sigma\delta+c_Rr_*^2=O(r_*^4)$ by~\eqref{eq:nf-direction}. Writing $r=r_*+y$ in the radial equation gives $\dot y=\beta y+O(y^2)$ with
\begin{equation}\label{eq:nf-radial-exponent}
 \beta=\frac{d}{dr}\bigl(\sigma\delta\,r+c_Rr^3\bigr)\Big|_{r=r_*}+O(r_*^4)
      =\sigma\delta+3c_Rr_*^2+O(r_*^4)
      =\beta_2r_*^2+O(r_*^4),\qquad\beta_2=2c_R,
\end{equation}
Here, we use $\sigma\delta=-c_Rr_*^2+O(r_*^4)$. The remainder is $O(r_*^4)$ because its $r$-derivative is $O(r^4+|\delta|r^2+\delta^2)$ and $\delta=O(r_*^2)$ on the branch. Hence, $\beta$ is the Floquet exponent of the periodic orbit in the radial direction.
Equivalently, $\beta=-2\sigma\delta+O(\delta^2)$ along the periodic branch.
Thus, $\beta_2<0$ gives radial attraction and $\beta_2>0$ gives radial repulsion.
The phase direction has a neutral multiplier equal to one, because time translation moves a point along the same orbit.
The other center multiplier over one period, with the period $T$ given in~\eqref{eq:nf-period} below, satisfies
\begin{equation*}
 m_{\rm rad}=e^{\beta T}=1+\beta_2T_0r_*^2+O(r_*^4),\qquad T_0=\frac{2\pi}{\omega}.
\end{equation*}

\begin{theorem}\label{thm:nf-local-classification}
Assume ${\mathbf{H}}_{1}$--${\mathbf{H}}_{4}$. A local family of periodic solutions bifurcates from $E^*$ and obeys~\eqref{eq:nf-direction}. Its radial stability on the center manifold is determined by the sign of $\beta_2$. If every noncritical characteristic root has negative real part, these periodic solutions are orbitally asymptotically stable in the full history space for $\beta_2<0$, and unstable for $\beta_2>0$. If a noncritical root has positive real part, the small periodic solutions are unstable in the full space regardless of their radial stability on the center manifold.
\end{theorem}
\begin{proof}
The isolated simple imaginary pair gives a two-dimensional center reduction. The nonzero crossing speed unfolds the pair transversally, and $c_R\ne0$ gives the nondegenerate radial balance~\eqref{eq:nf-direction}. Its linearization is~\eqref{eq:nf-radial-exponent}. The noncritical spectrum remains separated from the imaginary axis near the Hopf point. Stable transverse directions therefore remain stable, whereas any existing unstable transverse direction persists. Combining this transverse behavior with the radial exponent and the neutral phase direction proves the stated orbital stability conclusions.
\end{proof}
In particular, an attracting center-manifold branch at a later crossing does not remove an unstable mode created at an earlier crossing. The same qualification applies to Hopf points of an already unstable equilibrium, such as $E_0$ when $A_1A_2>1$.

On substituting $\delta=\mu_2r^2+O(r^4)$ into the angular equation~\eqref{eq:nf-angular}, the frequency is
\begin{equation*}
 \Omega=\omega+(\nu\mu_2+c_I)r^2+O(r^4).
\end{equation*}
Expanding its reciprocal gives
\begin{equation}\label{eq:nf-period}
 T=\frac{2\pi}{\Omega}=T_0[1+T_2r^2+O(r^4)],\qquad
 T_2=-\frac{c_I+\mu_2\nu}{\omega}.
\end{equation}
Consequently, $\mu_2$ in~\eqref{eq:nf-direction}, $\beta_2$ in~\eqref{eq:nf-radial-exponent} and $T_2$ in~\eqref{eq:nf-period}, are determined by $c=c_R+ic_I$ and $\lambda'_*=\sigma+i\nu$ alone. The sign of $T_2$ describes period change as amplitude increases. The period slope with respect to delay is
\begin{equation*}
 \left.\frac{dT}{d\tau}\right|_{\rm branch,\tau^*}=\frac{T_0T_2}{\mu_2}.
\end{equation*}
These two signs differ when $\mu_2<0$.
The leading and second-order profile is
\begin{equation*}
 x(t)=E^*+2r\operatorname{Re}(ve^{i\varphi(t)})+r^2[h_{11}+\operatorname{Re}(h_{20}e^{2i\varphi(t)})]+O(r^3),\qquad \varphi(t)=\Omega t+\varphi_0.
\end{equation*}
In particular, we have
\begin{equation*}
 x_1(t)=p+2r\cos\varphi(t)+O(r^2),\qquad x_2(t)=q+2\rho r\cos\varphi(t)+O(r^2).
\end{equation*}
The mean displacement is $r^2h_{11}$ to leading order. The mean and second harmonic take the same values at opposite phases, so their order-$r^2$ contributions cancel in a peak-to-peak difference. The shifts of the extrema affect that difference only at order $r^3$. Therefore, for half peak-to-peak amplitudes $\mathcal A_1,\mathcal A_2$, we have 
\begin{equation*}
 \mathcal A_1=2r+O(r^3),\qquad\mathcal A_2=2|\rho|r+O(r^3),\qquad \frac{\mathcal A_2}{\mathcal A_1}\longrightarrow|\rho|.
\end{equation*}
Both critical position components are nonzero because the gains are positive. The observable limits compared with simulations are consequently
\begin{equation*}
 \frac{\mathcal A_1^2}{\delta}\longrightarrow\frac4{\mu_2},\qquad \frac{T-T_0}{\delta}\longrightarrow\frac{T_0T_2}{\mu_2}.
\end{equation*}
These are one-sided limits along the existing periodic branch.
For $\mu_2<0$, both $\delta$ and the slope $4/\mu_2$ are negative, whereas $\mathcal A_1^2$ remains positive. The corresponding second-neuron slope is $4\rho^2/\mu_2$. In the convention used here, the first Lyapunov coefficient is $l_1=\operatorname{Re}(c) /\omega$; some conventions use $\operatorname{Re}(c) $ instead. The signs agree, but numerical values require the normalization to be specified.

If $v_{\rm new}=\alpha v$, with $\alpha\ne0$ complex, then $z_{\rm new}=z/\alpha$ and $\ell_{\rm new}^{\mathsf T}=\ell^{\mathsf T}/\alpha$ preserve the linear state and adjoint normalization. Substitution gives
\begin{equation*}
 c_{\rm new}=|\alpha|^2c,\qquad (\mu_2,\beta_2,T_2)_{\rm new}=|\alpha|^2(\mu_2,\beta_2,T_2).
\end{equation*}
Their signs are unchanged. The observable combinations $4|v_1|^2/\mu_2$, $T_0T_2/\mu_2$, and $|v_2/v_1|$ are invariant. The choice $v_1=1$ fixes the amplitude convention of the reported values.

Now introduce the parameter-dependent time variable $\widehat t=t/\tau$, and let $\widehat u(\widehat t)=u(\tau\widehat t)$. The delay becomes one
\begin{equation*}
 \frac{d\widehat u}{d\widehat t}=\tau\left[\mathbf L_0\widehat u(\widehat t)+\mathbf L_1\widehat u(\widehat t-1)+\tfrac12B(\widehat u,\widehat u)+\tfrac16C(\widehat u,\widehat u,\widehat u)+\cdots\right].
\end{equation*}
The fixed phase space is $C([-1,0],\mathbb R^6)$ and the parameter enters smoothly. With the same present-state eigenvector normalization, we have
\begin{equation*}
\begin{aligned}
 \widehat\lambda(\tau)&=\tau\lambda(\tau),& \widehat\omega&=\tau^*\omega,\\
 \widehat c&=\tau^*c,& \widehat\lambda'_*&=i\omega+\tau^*\lambda'_*.
\end{aligned}
\end{equation*}
The additional $i\omega$ arises because the time scale depends on $\tau$. Applying the coefficient definitions gives
\begin{equation*}
 \widehat\mu_2=\mu_2,\qquad\widehat\beta_2=\tau^*\beta_2,\qquad \widehat T_2=T_2-\frac{\mu_2}{\tau^*},\qquad\widehat l_1=l_1.
\end{equation*}

\section{Numerical simulations}
\label{sec:4}

In this section, we provide numerical simulations to verify the results of Sections~\ref{sec:weak} and~\ref{sec:3}. We also report the global dynamics observed in the simulations. All computations use the weak-kernel system~\eqref{main_model_gamma_weak} with $A_1,A_2>0$ and the parameter sets listed in Table~\ref{tab:params}. Except for set S3, we take $\xi=0.5$. For this value of $\xi$, equation~\eqref{eq:function_H} gives
\[
\mathcal H(\xi,\gamma)=1/\gamma+1+\gamma\ge 3
\]
for all $\gamma>0$. The proof of Theorem~\ref{thm:local_stability} shows that $K<1$ at $E_0$ when $A_1A_2<1$ and at $E_\pm$ when $A_1A_2>1$. By the same theorem, these equilibria are stable at $\tau=0$ under their respective conditions. Hence, the delay induces every oscillation reported below for $\xi=0.5$.
\subsection{Parameter sets and numerical methods}
\label{subsec:num-methods}

Two results from Section~\ref{sec:weak} determine the delay ranges used in the computations. Lemma~\ref{lem:tauP} gives the delay $\tau_P$ at which the uncoupled neuron loses stability and establishes boundedness of all solutions for $\tau<\tau_P$. For $K<1$, Proposition~\ref{prop:chart} gives the complete stability chart in terms of the delays $\tau_{\pm1,0}$. When $\xi=0.5$, we obtain $\tau_P=1.150614$ and $\omega_P=0.786151$.
For $\tau>\tau_P$, the factor $P(\cdot,\tau)$ has a root with positive real part. The coupling terms, bounded by $A_1$ and $A_2$, cannot offset the growth of large solutions. In every run above $\tau_P$ (sets S1, S2, and S4 at delays $1.16$, $1.20$, and $1.30$), $\max|x_1|$ grew exponentially. The measured growth rate was within $0.5\%$ of the real part of the rightmost root of $P(\cdot,\tau)$. For example, for set S1 at $\tau=1.2$, the measured rate was $0.010608$ and the predicted rate was $0.010605$. These runs above $\tau_P$ were used only to measure growth rates. All attractors and periodic solutions reported below were computed for admissible delays.
We therefore call the delays $0\le\tau<\tau_P$ admissible and restrict all subsequent simulations to this range. When $A_1=A_2$, we also use the symmetry described in Remark~\ref{rem:symmetry}.
\begin{table}[htp]
\centering\small\setlength{\tabcolsep}{3.2pt}
\caption{Parameter sets and closed-form predictions. Here $K=\sqrt{A_1A_2}\sech p\sech q$, with $p=q=0$ at $E_0$; $\mathcal H$ is given by~\eqref{eq:function_H}, $\tau_P$ by Lemma~\ref{lem:tauP}, and $\omega_s$ and $\tau_{s,0}$ by $\mathcal P_s$ and~\eqref{eq:critical_tau}. A dagger marks $\tau_{s,0}>\tau_P$. For S3 the thresholds at $\tau=0$ are given.}
\label{tab:params}
\begin{tabular}{llllllllllll}
\toprule
Set & $\xi$ & $\gamma$ & $(A_1,A_2)$ & Equilibrium & $K$ & $\mathcal H(\xi,\gamma)$ & $\tau_P$ & $\tau_{+1,0}$ & $\omega_{+1}$ & $\tau_{-1,0}$ & $\omega_{-1}$ \\
\midrule
S1 & $0.5$ & $1$ & $(0.8,0.8)$ & $E_0$ & $0.8000$ & $3.0000$ & $1.1506$ & $0.6816$ & $1.0611$ & $1.8293^{\dagger}$ & $0.3244$ \\
S1$'$ & $0.5$ & $1$ & $(1.6,0.4)$ & $E_0$ & $0.8000$ & $3.0000$ & $1.1506$ & $0.6816$ & $1.0611$ & $1.8293^{\dagger}$ & $0.3244$ \\
S2 & $0.5$ & $1$ & $(1.5,1.5)$ & $E_\pm$, $p=q=1.2878$ & $0.3943$ & $3.0000$ & $1.1506$ & $0.8903$ & $0.9384$ & $1.4714^{\dagger}$ & $0.5928$ \\
S3 & $0.1$ & $1$ & varied & \multicolumn{8}{l}{$\tau=0$: $E_0$ stable iff $\sqrt{A_1A_2}<\mathcal H=0.44$; $E_\pm$ stable iff $A>1.4382$ for $A_1=A_2=A$; $\tau_P=0.2013$}\\
S4 & $0.5$ & $20$ & $(0.8,0.8)$ & $E_0$ & $0.8000$ & $21.0500$ & $1.1506$ & $1.3209^{\dagger}$ & $1.0137$ & $1.0657$ & $0.3582$ \\
\bottomrule
\end{tabular}
\end{table}

\emph{Critical values.} For each equilibrium and each $s$, $\omega_s$ is the positive root of $\mathcal P_s(\omega^2)$ in~\eqref{eq:cubic_Ps}, and $\tau_{s,n}$ follows from~\eqref{eq:critical_tau}. The residual $|\Delta_s(i\omega_s)|$ at $\tau=\tau_{s,0}$ is below $6\times10^{-15}$ in all cases of Table~\ref{tab:validation}. The transversality value $\operatorname{Re}(\lambda'(\tau_{s,0}))$ is evaluated from~\eqref{eq:dlambda_dtau}.

\emph{Characteristic roots.} Characteristic roots are computed by pseudospectral collocation of the infinitesimal generator~\cite{BMV05}, applied in two ways. The first computation uses the full six-dimensional linearization~\eqref{eq:linearized_filtered_system} with $N=30$ Chebyshev nodes on $[-\tau,0]$, and $N=40$ for Table~\ref{tab:nf-coef}. The second treats each factor $\Delta_s$ separately through the three-dimensional realization $y'''+(2\xi+\gamma)y''+2\xi\gamma y'+s\gamma Ky+y'(t-\tau)+\gamma y(t-\tau)=0$ with $N=40$, followed by Newton's method on $\Delta_s$. The first computation does not use the factorization $\det D=\Delta_+\Delta_-$, so agreement between the two checks it.

\emph{Time integration.} We use the classical fourth-order Runge--Kutta method with step $h=\tau/M$, so that the delayed arguments fall on grid points or half-steps~\cite{BZ03}, with $M=200$ in most runs and $M=100$ or $M=400$ in some long runs. Half-step values of the delayed $x_1,x_2$ are obtained by cubic Hermite interpolation with $x_3=x_1'$ and $x_4=x_2'$ as slopes. The integrator preserves the subspaces $V_\pm$ of Remark~\ref{rem:symmetry} exactly in floating-point arithmetic, and its observed order is four. For S1 with $\tau=0.75$ and $M=50,100,\dots,800$, successive differences of $x_1(399.75)$ are $3.3\times10^{-9}$, $2.3\times10^{-10}$, $1.5\times10^{-11}$ and $9.7\times10^{-13}$. At $\tau=0$, for set S3, system~\eqref{main_model_gamma_weak} is an ODE system, and we integrate it with DOP853~\cite{HNW93} at relative tolerance $10^{-10}$.

\emph{Initial data.} We use a constant history $(\varphi_1,\varphi_2)$ on $(-\infty,0]$ with $x_3(0)=x_4(0)=0$. Since the chain variables represent the distributed delay over the whole past, this history requires $x_5(0)=\varphi_2$ and $x_6(0)=\varphi_1$. Unless stated otherwise, $\varphi_2\ne\pm\varphi_1$, so that the data lie outside the invariant subspaces of Remark~\ref{rem:symmetry}. In parameter sweeps, each run starts from the final segment of the previous run, resampled on the new grid and shifted by $10^{-5}$ in $x_1$ to break the symmetry.

\emph{Diagnostics.} As in Subsection~\ref{subsec:nf-direction}, the amplitude $\mathcal A_1$ is half the peak-to-peak value of $x_1$, measured on the last quarter of a run. The period $T$ is computed from interpolated upward crossings of the mean, and $\operatorname{corr}(x_1,x_2)$ serves as a phase index, equal to $-1$ for anti-phase and $+1$ for in-phase oscillations. Near a Hopf point the approach to the periodic solution is slow, at the rate $\beta=-2\sigma\delta+O(\delta^2)$ of~\eqref{eq:nf-radial-exponent}, so near-onset runs extend over $6\times10^4$ to $10^5$ time units. The relative change of the amplitude between the two halves of the recorded window is below $6\times10^{-5}$.

\emph{Onset from simulation.} For $\tau=\tau_{s,0}+\delta$ with $\delta\in\{\pm0.002,\pm0.004\}$, we integrate a perturbation of size $10^{-7}$ of the equilibrium and take the growth rate as the slope of the logarithm of successive peak heights in the linear regime. A quadratic fit of the growth rate in $\delta$ gives a simulated critical delay as its zero and a simulated value of $\sigma=\operatorname{Re}(\lambda'(\tau_{s,0}))  $ as its slope. 
Each run uses $M=200$ over $2500$ time units, and the growth rate is fitted on $500\le t\le2500$. Since the sampling delays are placed around the predicted value $\tau_{s,0}$, this computation is a local validation of the predicted crossing. It confirms that the growth rate changes sign inside the sampled interval and locates the zero independently of the formula. For the branches beyond $\tau_P$, only this linear-regime computation is performed.

\subsection{Stability thresholds and critical delays}
\label{subsec:num-chart}

\begin{figure}[htp]
\centering
\includegraphics[width=\textwidth]{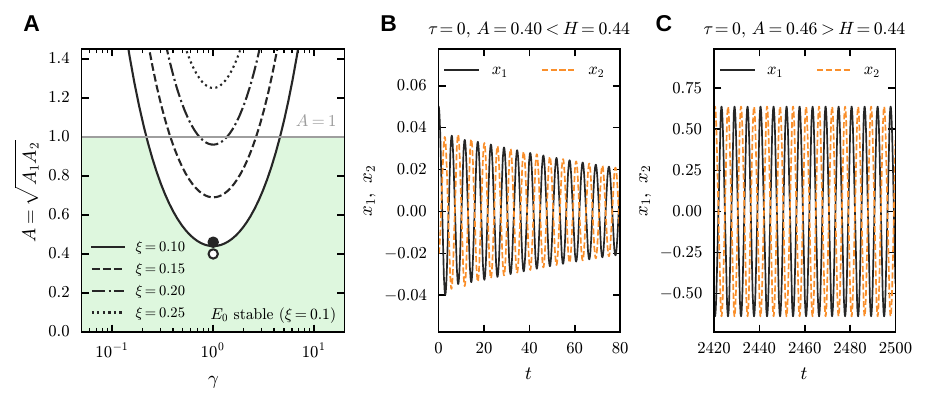}
\caption{The threshold at $\tau=0$ of Theorem~\ref{thm:local_stability}. (A) The curves are $A=\mathcal H(\xi,\gamma)$ for $\xi=0.10,0.15,0.20,0.25$, and the horizontal line is $A=1$. The stability boundary of $E_0$ is $A=\min\{1,\mathcal H(\xi,\gamma)\}$; for $\xi=0.25$, $\mathcal H>1$ for all $\gamma$, and the boundary is $A=1$. The shaded region is the stability region for $\xi=0.1$, and the two markers are the values of $A$ used in (B) and (C). (B) Set S3 at $\tau=0$ with $A_1=A_2=0.40<\mathcal H=0.44$: decay to $E_0$. (C) The same with $A_1=A_2=0.46>\mathcal H$: a sustained oscillation. In (B) and (C), $x_1$ is solid and $x_2$ is dashed. Panel (B) shows the first $80$ time units, and panel (C) shows the last $80$ time units of a run of length $2500$, on which $x_2=-x_1$. The history is $(\varphi_1,\varphi_2)=(0.05,-0.02)$.}
\label{fig:delay-free}
\end{figure}

Let $A:=\sqrt{A_1A_2}$. By Theorem~\ref{thm:local_stability}, $E_0$ is stable at $\tau=0$ if and only if $A<\min\{1,\mathcal H(\xi,\gamma)\}$. Remark~\ref{rem:threshold} identifies the factor associated with each inequality. Figure~\ref{fig:delay-free}A shows the region around $\gamma=1$ where $\mathcal H<1$. This region shrinks as $\xi$ increases and is absent at $\xi=0.25$, consistent with the bound $\xi<(\sqrt{2}-1)/2\approx0.2071$ in Remark~\ref{rem:threshold}.
For set S3, $\xi=0.1$ and $\gamma=1$ give $\mathcal H=0.44$. Figure~\ref{fig:delay-free}B shows that the solution decays to $E_0$ when $A=0.40$. When $A=0.46$, Figure~\ref{fig:delay-free}C shows growth toward a sustained anti-phase oscillation with $\operatorname{corr}(x_1,x_2)=-1$. The periodic solution has amplitude $0.638$ and period $5.736$. The measured period agrees with $2\pi/\sqrt{1+2\xi\gamma}\approx5.736$. Thus, under weak damping, the filter alone destabilizes the anti-phase mode at $\tau=0$.
For $E_\pm$ with $A_1=A_2=A$, the corresponding stability condition for set S3 is $K<\mathcal H$, which is equivalent to $A>1.4382$.

\begin{figure}[htp]
\centering
\includegraphics[width=0.68\textwidth]{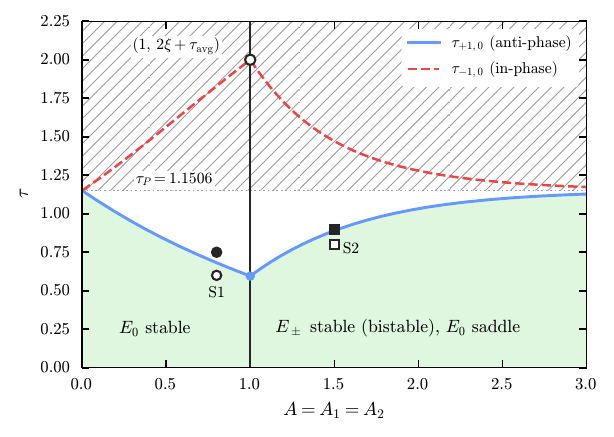}
\caption{Stability chart for $\xi=0.5$, $\gamma=1$ and $A_1=A_2=A$. The solid curve is the anti-phase delay $\tau_{+1,0}$ and the dashed curve the in-phase delay $\tau_{-1,0}$. For $A<1$ the curves refer to $E_0$, and for $A>1$ to $E_\pm$, since $E_0$ is unstable there by Theorem~\ref{thm:unstable}. The shaded region is where the corresponding equilibrium is locally asymptotically stable by Proposition~\ref{prop:chart}. The open circle is the double-zero point $(1,2\xi+\gavg)$, and the filled dot $(1,0.5953)$ is the limit of $\tau_{+1,0}$ as $A\to1$. The hatched region $\tau>\tau_P$ lies outside the simulated range of Lemma~\ref{lem:tauP}. The circles mark set S1 at $\tau=0.60$ and $0.75$, used in Figure~\ref{fig:E0-onset}, and the squares mark set S2 at $\tau=0.80$ and $0.90$, used in Figure~\ref{fig:Epm}.}
\label{fig:chart}
\end{figure}

Figure~\ref{fig:chart} shows the stability boundaries of $E_0$ and $E_\pm$ in the $(A,\tau)$ plane for $\xi=0.5$, $\gamma=1$, and $A_1=A_2=A$. For $A<1$, the curves give the delays $\tau_{s,0}$ for $E_0$ with $K=A$. For $A>1$, they give the delays $\tau_{s,0}$ for $E_\pm$ with $K=A\sech^2 p$. In both cases, $K<1$. By Proposition~\ref{prop:chart}, the corresponding equilibrium is stable for $\tau$ below the lower of the two curves and unstable above it. No stability switches occur.
The anti-phase curve $\tau_{+1,0}$ is V-shaped, with a minimum of $0.5953$ at $A=1$. The curve decreases toward this minimum for $A<1$ and increases for $A>1$. Since $K\to0$ both as $A\to0$ and as $A\to\infty$, the curve approaches $\tau_P$ in both limits. The in-phase curve $\tau_{-1,0}$ lies above $\tau_P$ for all $A$ and ends at $(1,2\xi+\gavg)=(1,2)$, where $\gavg=1/\gamma$ for the weak kernel. As the curve approaches this point, $\omega_{-1}\to0$. At the endpoint, the derivative $\partial_\lambda\Delta^{G}_{-}(0,\tau)=2\xi-\tau+\gavg$ obtained in the proof of Theorem~\ref{thm:simple} vanishes. Hence, the zero root of $\Delta_{-1}$ at this point is not simple.
Figure~\ref{fig:chart} also shows how the hypothesis on the remaining roots restricts the range of delays in Theorem~\ref{th3}. The zero-root condition alone allows $\tau<2\xi+\gavg=2$. At $A=1$, the anti-phase factor $\Delta_{+1}$ has a pair of roots with positive real part for $\tau>0.5953$, where $0.5953$ is the limiting value of $\tau_{+1,0}$ as $A\to1$. Thus, Theorem~\ref{th3} applies for $\tau<0.5953$. When $0.5953<\tau<2\xi+\gavg$, the real root passes through the origin as $A$ crosses $1$, and $E_0$ remains unstable.
Figure~\ref{fig:weak_region} shows how this restriction depends on $\gamma$ for $\xi=0.5$. When $\gamma\lesssim6.79$, the limiting value of $\tau_{+1,0}$ as $A\to1^-$ lies below $2\xi+\gavg$, so the Hopf condition determines stability near $A=1$. For larger $\gamma$, the zero-root condition $\tau<2\xi+\gavg$ determines the stability boundary. For $\gamma=1$, the stability boundary of $E_0$ near $A=1$ is $\tau_{+1,0}\approx0.60$.

\begin{figure}[htp]
\centering
\includegraphics[width=\textwidth]{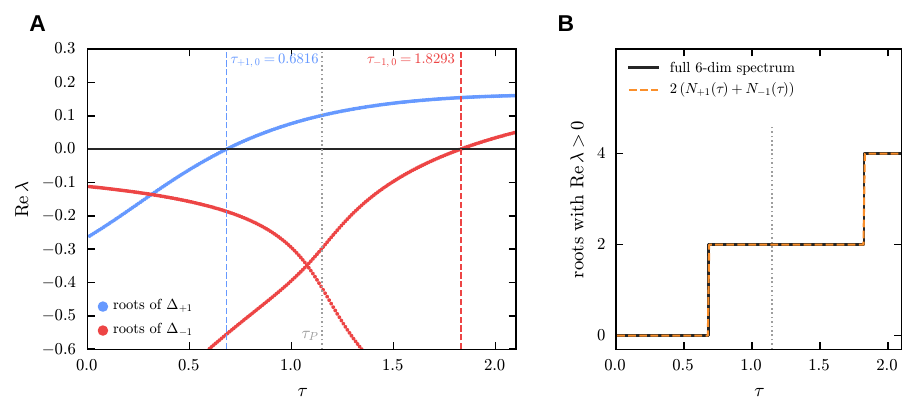}
\caption{Characteristic roots for set S1. (A) Real parts of the roots of $\Delta_{+1}$ and $\Delta_{-1}$ with $\operatorname{Im}\lambda\ge0$ versus $\tau$, computed by pseudospectral collocation with Newton refinement. Dashed vertical lines mark the critical delays $\tau_{\pm1,0}$ from~\eqref{eq:critical_tau}, and the dotted line marks $\tau_P$. (B) The solid line is the number of roots with positive real part of the full six-dimensional linearization, and the dashed line is $2\bigl(N_{+1}(\tau)+N_{-1}(\tau)\bigr)$ from Proposition~\ref{prop:chart}.}
\label{fig:spectrum}
\end{figure}

Figure~\ref{fig:spectrum} and Table~\ref{tab:validation} test these predictions for individual parameter sets. For S1, Figure~\ref{fig:spectrum}A shows that the characteristic roots of the two factors cross the imaginary axis from left to right at their respective critical delays, $\tau_{+1,0}=0.681586$ and $\tau_{-1,0}=1.829315$. The number of roots with positive real part increases from $0$ to $2$ at the first crossing and from $2$ to $4$ at the second. Figure~\ref{fig:spectrum}B shows that the full six-dimensional linearization gives the same count at all $211$ sampled delays in $[0.01,2.1]$, in agreement with Proposition~\ref{prop:chart}.
Table~\ref{tab:validation} extends the comparison to eight branches, including branches beyond $\tau_P$ and the anti-phase branch of the unstable origin for S2. At the origin for S2, $K=1.5>1$, so Proposition~\ref{prop:chart} does not apply. In this case, $\mathcal P_{+1}$ has a positive constant term and two positive roots. The table reports the root corresponding to the smaller critical delay.
For each branch, the critical delays obtained from the formula, the spectrum, and the simulations agree to within $2\times10^{-9}$. Table~\ref{tab:validation} lists these deviations computed from the unrounded values. The values of $\sigma$ obtained from equation~\eqref{eq:dlambda_dtau} and from the simulations agree with a relative error below $10^{-5}$. The periods of the linear oscillations agree with $2\pi/\omega_s$ with a relative error below $2\times10^{-6}$. For every parameter set considered, all critical delays $\tau_{s,n}$ with $n\ge1$ lie beyond $\tau_P$.

\begin{table}[htp]
\centering\small\setlength{\tabcolsep}{3.5pt}
\caption{Critical delays and transversality from three independent computations. The formula uses $\mathcal P_s$ and~\eqref{eq:critical_tau}, with $\sigma$ from~\eqref{eq:dlambda_dtau}; the spectrum is computed by pseudospectral collocation and Newton's method; the simulation uses growth rates of $10^{-7}$ perturbations. The deviation columns give, from the unrounded values, the absolute deviations of the critical delays from the spectrum and from simulation, and the relative deviations of the simulated $\sigma$ and of the simulated period $T_{\rm sim}$ of the linear oscillation from $2\pi/\omega_s$. A dagger marks $\tau_{s,0}>\tau_P$. A double dagger marks a perturbation placed in an invariant subspace of Remark~\ref{rem:symmetry}.}
\label{tab:validation}
\begin{tabular}{llllllllll}
\toprule
Set & Eq. & $s$ & $\omega_s$ & $\tau_{s,0}$ & \multicolumn{2}{c}{deviation of $\tau_{s,0}$} & $\sigma=\mathrm{Re}\,\lambda'(\tau_{s,0})$ & \multicolumn{2}{c}{relative deviation} \\
\cmidrule(lr){6-7}\cmidrule(lr){9-10}
 & & & & formula & spectrum & simulation & formula & $\sigma$, simulation & $T_{\rm sim}$ \\
\midrule
S1 & $E_0$ & $+1$ & $1.061115$ & $0.681586$ & $1.1\cdot10^{-16}$ & $2.5\cdot10^{-11}{}^{\ddagger}$ & $0.3020$ & $2.6\cdot10^{-7}$ & $5.9\cdot10^{-7}$ \\
S1 & $E_0$ & $-1$ & $0.324372$ & $1.829315^{\dagger}$ & $2.2\cdot10^{-16}$ & $3.4\cdot10^{-12}{}^{\ddagger}$ & $0.2231$ & $7.0\cdot10^{-6}$ & $5.2\cdot10^{-7}$ \\
S1$'$ & $E_0$ & $+1$ & $1.061115$ & $0.681586$ & $1.1\cdot10^{-16}$ & $2.5\cdot10^{-11}$ & $0.3020$ & $2.6\cdot10^{-7}$ & $5.9\cdot10^{-7}$ \\
S2 & $E_+$ & $+1$ & $0.938361$ & $0.890336$ & $7.8\cdot10^{-16}$ & $4.9\cdot10^{-10}$ & $0.2599$ & $3.1\cdot10^{-6}$ & $4.0\cdot10^{-7}$ \\
S2 & $E_+$ & $-1$ & $0.592769$ & $1.471361^{\dagger}$ & $2.2\cdot10^{-16}$ & $1.8\cdot10^{-9}{}^{\ddagger}$ & $0.2044$ & $3.9\cdot10^{-6}$ & $1.7\cdot10^{-7}$ \\
S2 & $E_0$ & $+1$ & $1.217021$ & $0.412556$ & $1.7\cdot10^{-16}$ & $4.0\cdot10^{-11}{}^{\ddagger}$ & $0.3538$ & $6.3\cdot10^{-6}$ & $8.7\cdot10^{-7}$ \\
S4 & $E_0$ & $-1$ & $0.358175$ & $1.065676$ & $<10^{-16}$ & $3.0\cdot10^{-12}{}^{\ddagger}$ & $0.3038$ & $3.0\cdot10^{-6}$ & $1.6\cdot10^{-6}$ \\
S4 & $E_0$ & $+1$ & $1.013714$ & $1.320946^{\dagger}$ & $6.7\cdot10^{-16}$ & $6.6\cdot10^{-11}{}^{\ddagger}$ & $0.1242$ & $6.7\cdot10^{-6}$ & $9.5\cdot10^{-8}$ \\
\bottomrule
\end{tabular}
\end{table}

\subsection{Periodic solutions and the filter rate}
\label{subsec:num-periodic}

\begin{figure}[htp]
\centering
\includegraphics[width=\textwidth]{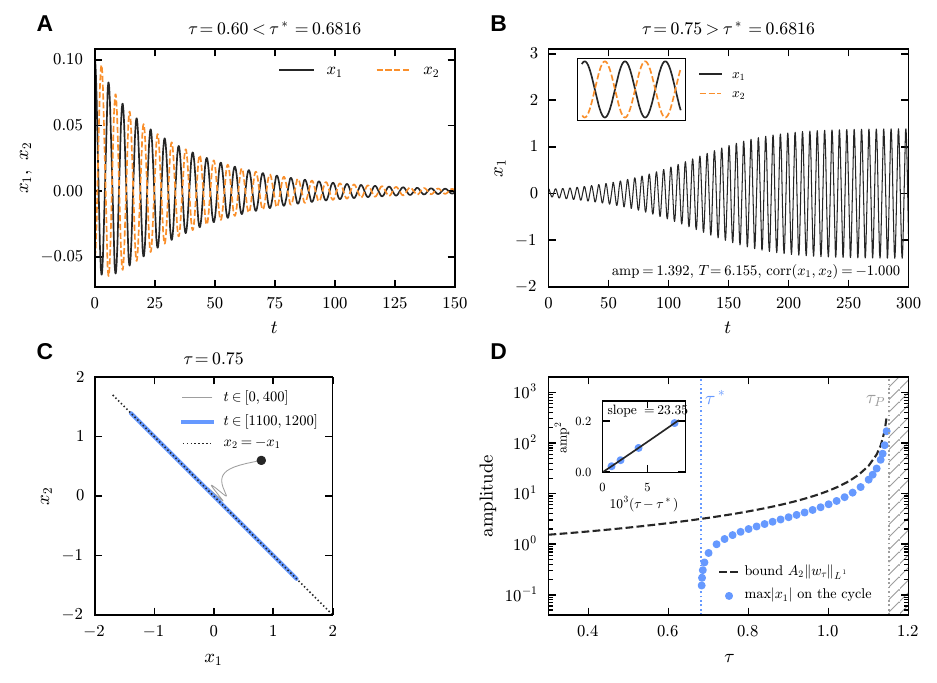}
\caption{Onset of oscillations at $E_0$ for set S1, with $\tau^*=\tau_{+1,0}=0.681586$. (A) At $\tau=0.60$, $x_1$ and the dashed $x_2$ decay to $E_0$. (B) At $\tau=0.75$, the solution converges to an anti-phase periodic solution; the inset shows $x_1$ and $x_2$ over the last $15$ time units. Panels (A) and (B) use the history $(0.1,-0.05)$. (C) At $\tau=0.75$ with history $(0.8,0.6)$, the grey transient on $t\in[0,400]$ reaches the anti-diagonal, and the periodic orbit, plotted for $t\in[1100,1200]$, lies on it. (D) $\max|x_1|$ on the periodic orbit versus $\tau$ on a logarithmic scale, obtained by continuation in $\tau$, together with the dashed bound $A_2\|w_\tau\|_{L^1}$ of Lemma~\ref{lem:tauP}. The inset shows the squared amplitude versus $\tau-\tau^*$, with slope $23.35$.}
\label{fig:E0-onset}
\end{figure}

For set S1, $E_0$ loses stability at $\tau^*=\tau_{+1,0}=0.681586$ with frequency $\omega_{+1}=1.061115$. Figure~\ref{fig:E0-onset}A shows that the solution decays to $E_0$ at $\tau=0.60$. At $\tau=0.75$, the solution in Figure~\ref{fig:E0-onset}B converges to a periodic solution with amplitude $1.392$, period $6.155$, and $\operatorname{corr}(x_1,x_2)=-1$ to three decimals. The anti-phase oscillation agrees with the prediction of the critical eigenvector in Section~\ref{sec:3}, for which $\rho=-s=-1$. For the histories simulated, the in-phase component decays and the orbit approaches the anti-diagonal $x_2=-x_1$, as shown in Figure~\ref{fig:E0-onset}C. The condition $\tau<\tau_{-1,0}$ gives this decay near $E_0$, but it does not by itself determine the transverse stability of the periodic orbit.
Set S1$'$ has unequal gains $A_1=1.6$ and $A_2=0.4$, with the same product $A_1A_2$ as set S1. By Section~\ref{sec:3}, the two sets therefore have the same values of $K$, $\tau^*$, $\omega$, $F$, $\mathcal N$, and $\lambda'_*$. At $\tau=\tau^*+0.002$, the oscillation for S1$'$ has $\operatorname{corr}(x_1,x_2)=-0.99999999$. The measured amplitude ratio is $\mathcal A_2/\mathcal A_1=2.0065$, close to the predicted limiting value $|\rho|=\sqrt{A_1/A_2}=2$. The difference is of order $\delta$, so $x_2$ is close to, but not exactly, a multiple of $x_1$.
Figure~\ref{fig:E0-onset}D traces the periodic solution for S1 from $\tau^*$ to $\tau_P$. The onset is soft. Near $\tau^*$, the inset shows that the squared amplitude grows linearly with $\tau-\tau^*$, with slope $4/\mu_2$ as predicted by the normal form. Subsection~\ref{subsec:num-nf} examines this prediction in detail. As $\tau\to\tau_P$, the amplitude increases steeply, reaching $18.9$ at $\tau=1.1$ and $171$ at $\tau=1.145$. Throughout the branch, the amplitude remains below the bound $A_2\|w_\tau\|_{L^1}$ given by Lemma~\ref{lem:tauP}. At $\tau=0.9$, for example, the amplitude is $3.42$ and the bound is $6.53$. The bound diverges as $\tau\to\tau_P$.

\begin{figure}[htp]
\centering
\includegraphics[width=\textwidth]{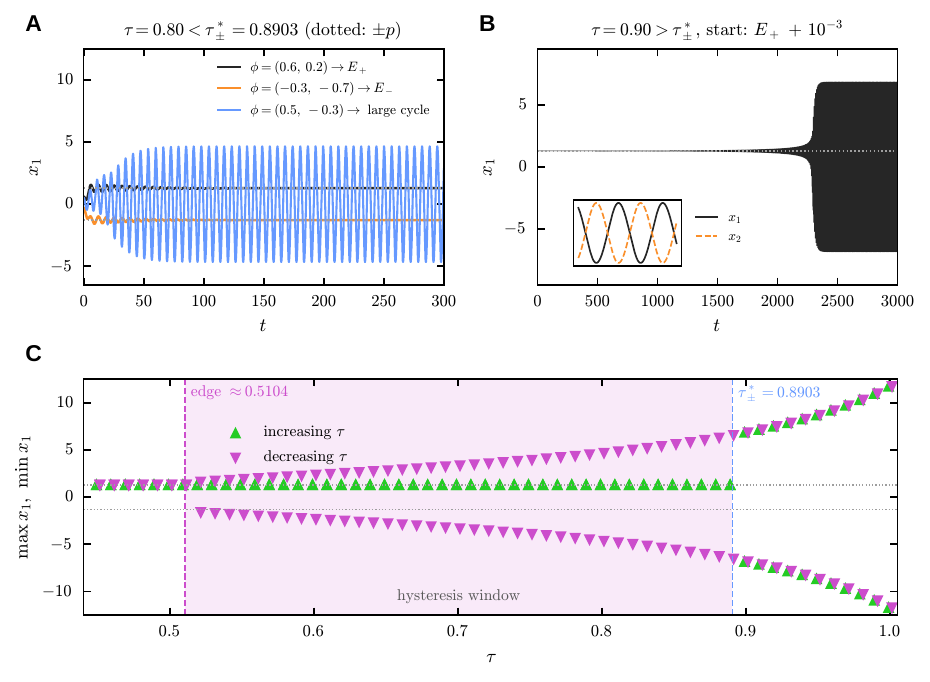}
\caption{Set S2, with $A_1=A_2=1.5$ and $\tau^*_\pm=0.890336$. (A) At $\tau=0.80$, the histories $(0.6,0.2)$, $(-0.3,-0.7)$ and $(0.5,-0.3)$ converge to $E_+$, to $E_-$ and to a large anti-phase periodic solution, respectively; the dotted lines are $x_1=\pm p$. (B) At $\tau=0.90$, the history $(p+10^{-3},p-10^{-3})$ leaves $E_+$ and converges to the large anti-phase orbit; the inset shows $x_1$ and $x_2$ over the last $15$ time units. (C) Maximum and minimum of $x_1$ after transients. Upward triangles are for increasing $\tau$ and downward triangles for decreasing $\tau$, and each run starts from the final state of the previous one. The shaded band is the hysteresis window between the transverse stability edge of the large orbit, near $0.5104$, and $\tau^*_\pm$.}
\label{fig:Epm}
\end{figure}

For set S2, $A_1=A_2=1.5$. At the origin, $K=1.5>1$, so $\Delta_{-1}(0)=\gamma(1-K)<0$. By Theorem~\ref{thm:unstable}, $\Delta_{-1}$ has a positive real root, and hence the origin is unstable. At the equilibria $E_\pm=\pm(p,p,0,0,p,p)$, we have $p=1.287839$ and $K=0.394313<1$. By Proposition~\ref{prop:chart}, both equilibria are stable for $\tau<\tau^*_\pm$ and unstable for $\tau>\tau^*_\pm$, where $\tau^*_\pm:=\tau_{+1,0}=0.890336$. The corresponding frequency is $\omega_{+1}=0.938361$. The in-phase delay $\tau_{-1,0}=1.4714$ exceeds $\tau_P$.
Figure~\ref{fig:Epm}A shows that three attractors coexist at $\tau=0.80$. They are $E_+$, $E_-$, and a large anti-phase periodic solution centered at the origin with amplitude $4.66$. This periodic branch originates in the invariant subspace $V_-$ of Remark~\ref{rem:symmetry} at the anti-phase Hopf point of the unstable origin. Table~\ref{tab:validation} gives the corresponding delay $\tau_{+1,0}=0.412556$. At this point, $\mu_2>0$ and $\beta_2<0$ by Table~\ref{tab:nf-coef}, so the branch is forward and attracting within $V_-$. The positive real root of $\Delta_{-1}$ is the only characteristic root with positive real part other than the critical pair, so the number $n_u$ of noncritical roots with positive real part is $1$ in Table~\ref{tab:nf-coef}. By Theorem~\ref{thm:nf-local-classification} and the discussion following it, the small periodic solutions are unstable in the full phase space in a direction transverse to $V_-$. 
We measured the transverse Floquet exponent of the large orbit as follows. The orbit was first settled at $\tau=0.53$. At each of the delays $0.508$, $0.509$, $0.5095$, $0.5105$, $0.511$ and $0.512$, we started from this orbit with a perturbation of size $10^{-6}$ that breaks the anti-phase symmetry and integrated with $M=200$ over $6000$ time units. The maxima of $|x_1+x_2|$ over successive windows of two periods were fitted to an exponential for $t>300$, while they stayed between $10^{-11}$ and $10^{-3}$. A linear fit of the six exponents in $\tau$ crosses zero at $\tau\approx0.5104$ with slope $-2.82$. For example, the exponent is $-0.00173$ at $\tau=0.511$. 
Beyond this delay, the large periodic solution attracts an open set of initial data.
At $\tau=0.90>\tau^*_\pm$, a perturbation of $E_+$ of size $10^{-3}$ grows at the rate $\sigma(\tau-\tau^*_\pm)\approx2.5\times10^{-3}$. No small periodic solution appears near $E_+$. At $t\approx2270$, the solution leaves the neighborhood of $E_+$ and approaches the large anti-phase orbit with amplitude $6.84$, as shown in Figure~\ref{fig:Epm}B. This behavior agrees with the normal form at $E_\pm$. Table~\ref{tab:nf-coef} gives $\sigma>0$ and $c_R>0$, so $\mu_2<0$ and $\beta_2>0$. By the table in Subsection~\ref{subsec:nf-direction}, the Hopf bifurcation at $E_\pm$ is subcritical. Repelling periodic solutions surround $E_\pm$ for $\tau<\tau^*_\pm$, and no periodic solutions exist near these equilibria for $\tau>\tau^*_\pm$. Subsection~\ref{subsec:num-nf} gives a direct computation of the unstable branch.
The loss of stability at $E_\pm$ and the change in transverse stability of the large orbit account for the hysteresis in Figure~\ref{fig:Epm}C. As $\tau$ increases, the solutions remain at $E_+$ through $\tau=0.89$ and jump to the large periodic solution at $\tau=0.90$, just above $\tau^*_\pm$. As $\tau$ decreases, the solutions remain on the large orbit down to $\tau=0.52$ and approach $E_+$ or $E_-$ at $\tau=0.51$. Thus, stable equilibrium and periodic responses coexist for approximately $0.5104<\tau<0.8903$. The lower endpoint is the delay at which the large orbit changes transverse stability, and the upper endpoint is the critical delay $\tau^*_\pm$.

\begin{figure}[htp]
\centering
\includegraphics[width=\textwidth]{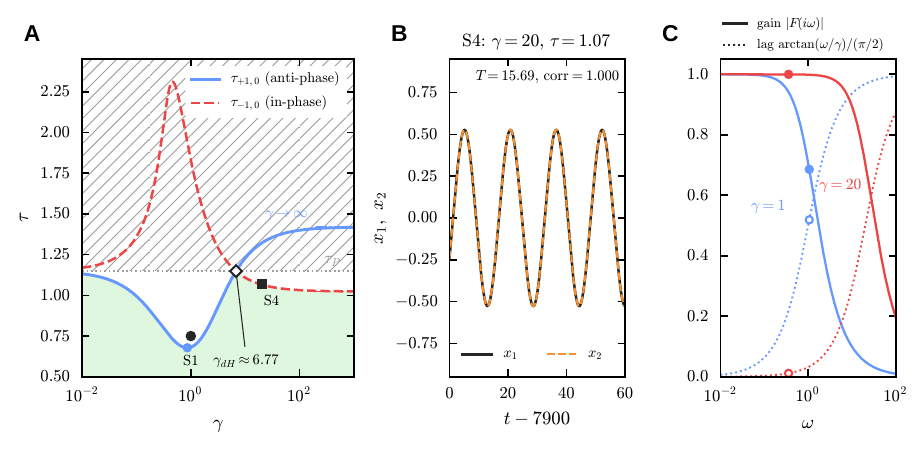}
\caption{Role of the filter rate at $E_0$ for $\xi=0.5$ and $A_1=A_2=0.8$. (A) The first critical delays versus $\gamma$: $\tau_{+1,0}$ is solid and $\tau_{-1,0}$ is dashed. The dash-dotted segments are the limits as $\gamma\to\infty$, the small dot on the solid curve marks the minimum of $\tau_{+1,0}$, and the diamond marks the crossing at $\gamma_{dH}\approx6.77$. The black circle marks the simulation of Figure~\ref{fig:E0-onset}(B), set S1 at $\gamma=1$ and $\tau=0.75$, and the black square marks that of panel (B), set S4 at $\gamma=20$ and $\tau=1.07$. (B) Set S4 at $\tau=1.07$ with history $(0.01,-0.004)$: an in-phase periodic solution after a transient of $7900$ time units. (C) The gain $|F(i\omega)|$, solid, and the normalized phase lag $\arctan(\omega/\gamma)/(\pi/2)$, dotted, for $\gamma=1$ and $\gamma=20$. The markers are at the first critical frequencies, $\omega_{+1}=1.0611$ for $\gamma=1$ and $\omega_{-1}=0.3582$ for $\gamma=20$.}
\label{fig:gamma}
\end{figure}

Figure~\ref{fig:gamma}A shows the first critical delays of $E_0$ as functions of $\gamma$ for $\xi=0.5$ and $A=0.8$. As $\gamma\to0$, $F(\lambda)\to0$ for each fixed $\lambda\ne0$. In this limit, the filter removes the coupling, and each neuron behaves as the uncoupled oscillator of Lemma~\ref{lem:tauP}. Hence, both critical delays $\tau_{\pm1,0}$ tend to $\tau_P$. As $\gamma\to\infty$, $F(\lambda)\to1$ by Remark~\ref{rem:effective-delay}, and the critical delays approach those for instantaneous coupling. The limiting characteristic equation is
\[
\lambda^2+2\xi\lambda+e^{-\lambda\tau}+sK=0.
\]
The crossing frequency satisfies
\[
\omega^4+(4\xi^2-2sK)\omega^2+K^2-1=0.
\]
For $s=+1$, the crossing frequency is $0.9853$ and the critical delay is $1.4200$. For $s=-1$, the corresponding values are $0.3630$ and $1.0234$.
The anti-phase delay $\tau_{+1,0}$ attains its minimum of $0.6779$ at $\gamma=0.8609$. The two curves intersect at a double Hopf point with $\gamma_{dH}=6.7690$ and $\tau=1.1485$, just below $\tau_P$. Anti-phase oscillations appear first for $\gamma<\gamma_{dH}$, whereas in-phase oscillations appear first for $\gamma>\gamma_{dH}$.

For set S4, $\gamma=20$, and the first crossing occurs in the in-phase mode at $\tau_{-1,0}=1.065676$ with frequency $\omega_{-1}=0.358175$. Figure~\ref{fig:gamma}B shows the in-phase oscillation at $\tau=1.07$, where $\operatorname{corr}(x_1,x_2)=1$. Its period is $15.69$, well below the critical period $2\pi/\omega_{-1}=17.542$, even though $\delta=\tau-\tau_{-1,0}\approx0.0043$. The normal form gives the period slope $dT/d\tau=T_0T_2/\mu_2=-527.8$ in Table~\ref{tab:nf-sim}. At this value of $\delta$, the first-order prediction is $T\approx15.26$. The quadratic term in the fit to the simulations, $2.48\times10^4\,\delta^2\approx0.46$, accounts for the remaining difference.
Figure~\ref{fig:gamma}C relates the exchange of the two branches to the transfer function $F(i\omega)=\gamma/(\gamma+i\omega)$ in equation~\eqref{eq:transfer_function}. At the anti-phase frequency $\omega=1.0611$ for S1 with $\gamma=1$, the filter has gain $|F|=0.686$ and adds a phase lag of $46.7^\circ$. At the in-phase frequency $\omega=0.3582$ for S4 with $\gamma=20$, the gain is $0.9998$ and the phase lag is $1.0^\circ$, so the coupling acts almost instantaneously.

\subsection{Comparison with the normal form}
\label{subsec:num-nf}

Table~\ref{tab:nf-coef} lists the quantities from Section~\ref{sec:3} computed in the original time $t$ with the normalization $v_1=1$ and $\ell^{\mathsf T}D'(i\omega)v=1$. These include the crossing derivative $\lambda'_*=\sigma+i\nu$ and the cubic coefficient $c$ from~\eqref{eq:nf-c}. The coefficients $\mu_2$, $\beta_2$, and $T_2$ are given by~\eqref{eq:nf-direction}, \eqref{eq:nf-radial-exponent}, and~\eqref{eq:nf-period}, respectively. 
The last column gives $n_u$ at $\tau_{s,0}$, which we obtained from the full six-dimensional spectrum. 
Before comparing the results with simulations, we checked the identities in Section~\ref{sec:3} numerically at every Hopf point in Table~\ref{tab:nf-coef}. The vectors $v$ and $\widetilde\ell$ are right and left null vectors of $D(i\omega)$, respectively. The normalization $\mathcal N$ agrees with both~\eqref{eq:nf-N} and $2\partial_\lambda\Delta_s/(\gamma+\lambda_0)$. The crossing derivative $\lambda'_*$ agrees with~\eqref{eq:dlambda_dtau}, and the cross-pairing $\langle\Psi,\bar\Phi\rangle$ vanishes. The explicit vectors in~\eqref{eq:nf-h20-explicit}--\eqref{eq:nf-h11-explicit} agree with the solutions of~\eqref{eq:nf-h}. Three computations give the same cubic coefficient $c$. We used~\eqref{eq:nf-c}, the component form $(R_3+R_4/\rho)/(2\mathcal N)$, and the projected formula in~\eqref{eq:nf-hassard-c} with~\eqref{eq:nf-W-solutions}--\eqref{eq:nf-g21}. All numerical discrepancies in these checks were below $6\times10^{-15}$.

We computed the coefficients for the rescaled system with $\widehat t=t/\tau$. We obtained the null vectors by singular value decomposition, evaluated the bilinear form by Gauss--Legendre quadrature, and used the Taylor coefficients of $\tanh$~\cite{H81}. The computed coefficients satisfy the scaling relations from Subsection~\ref{subsec:nf-direction} to within $2\times10^{-14}$
\[
\widehat c=\tau^*c,\qquad
\widehat\mu_2=\mu_2,\qquad
\widehat\beta_2=\tau^*\beta_2,\qquad
\widehat T_2=T_2-\frac{\mu_2}{\tau^*}.
\]
We also verified that $c(E_-)=c(E_+)$. Hypotheses ${\mathbf H}_1$--${\mathbf H}_4$ hold at every Hopf point in the table. At each point, $\partial_\lambda\Delta_s(i\omega)\ne0$ and $\Delta_{-s}(i\omega)\ne0$, and the full spectrum has no further roots on the imaginary axis. Table~\ref{tab:nf-coef} gives $\sigma>0$ and $c_R\ne0$ at each point.

\begin{table}[htp]
\centering\small\setlength{\tabcolsep}{4pt}
\caption{Normal-form quantities of Section~\ref{sec:3}, in the original time with $v_1=1$ and $\ell^{\mathsf T}D'(i\omega)v=1$. For S2 the row $E_\pm$ applies to both nonzero equilibria, since $c(E_-)=c(E_+)$. $n_u$ is the number of noncritical roots with $\operatorname{Re}(\lambda)  >0$ at $\tau_{s,0}$.}
\label{tab:nf-coef}
\begin{tabular}{llllllllll}
\toprule
Set & Eq. & $s$ & $\tau_{s,0}$ & $\lambda'_*=\sigma+i\nu$ & $c=c_R+ic_I$ & $\mu_2$ & $\beta_2$ & $T_2$ & $n_u$ \\
\midrule
S1 & $E_0$ & $+1$ & $0.681586$ & $0.3020-0.1858\,i$ & $-0.05173-0.06899\,i$ & $0.17130$ & $-0.10345$ & $0.09501$ & $0$ \\
S1$'$ & $E_0$ & $+1$ & $0.681586$ & $0.3020-0.1858\,i$ & $-0.12932-0.17248\,i$ & $0.42826$ & $-0.25864$ & $0.23752$ & $0$ \\
S4 & $E_0$ & $-1$ & $1.065676$ & $0.3038-0.1061\,i$ & $-0.02005+0.71812\,i$ & $0.06599$ & $-0.04010$ & $-1.98540$ & $0$ \\
S2 & $E_0$ & $+1$ & $0.412556$ & $0.3538-0.0987\,i$ & $-0.07038-0.09202\,i$ & $0.19889$ & $-0.14075$ & $0.09174$ & $1$ \\
S2 & $E_\pm$ & $+1$ & $0.890336$ & $0.2599-0.2165\,i$ & $0.09540+0.14060\,i$ & $-0.36703$ & $0.19080$ & $-0.23454$ & $0$ \\
\bottomrule
\end{tabular}
\end{table}

On all four branches at $E_0$, $c_R<0$ and $\sigma>0$, so $\mu_2>0$ and $\beta_2<0$. For sets S1, S1$'$, and S4, $n_u=0$. By Theorem~\ref{thm:nf-local-classification}, the bifurcating periodic solutions are orbitally asymptotically stable. This classification explains the soft onset of oscillations in Figure~\ref{fig:E0-onset}D and Figure~\ref{fig:gamma}B. For set S2, $n_u=1$ at the unstable origin. As described in Subsection~\ref{subsec:num-periodic}, the bifurcating periodic solutions are attracting within $V_-$ and unstable in the full phase space. These four branches are the first crossings of $E_0$. A later crossing can have the opposite criticality. For S1, the in-phase crossing at $\tau_{-1,0}=1.829315>\tau_P$ has $\operatorname{Re}(c) =0.1407>0$.
Sets S1 and S1$'$ illustrate the result in Section~\ref{sec:3} for equilibria with a fixed product $A_1A_2$. The two sets have the same values of $\tau^*$, $\omega$, and $\lambda'_*$. The ratio of their cubic coefficients, $c(\mathrm{S}1')/c(\mathrm{S}1)=2.5$, equals the ratio $4/1.6$ of their respective values of $|\rho|(A_1+A_2)$. The two branches have the same criticality. As $\delta\to0$, the ratio of the amplitude of the first neuron in S1$'$ to its amplitude in S1 tends to $1/\sqrt{2.5}$. At finite $\delta$, higher-order terms change this ratio.
For S2 at $E_\pm$, $c_R>0$ and $\sigma>0$, so this Hopf bifurcation is subcritical. Using the decomposition $c=c_{\rm direct}+c_{\rm quadratic}$ from Section~\ref{sec:3}, we obtain
\[
c_{\rm direct}=0.03841+0.05463\,i,\qquad
c_{\rm quadratic}=0.05699+0.08597\,i.
\]
Thus, quadratic feedback through $h_{20}$ and $h_{11}$ accounts for approximately $60\%$ of $c_R$.
The first Hopf bifurcation at a nonzero equilibrium is not always subcritical. For $A_1=A_2=1.1$, $\xi=2$ and $\gamma=0.5$, the equilibrium $E_+$ has $p=q=0.553235$ and $K=0.821756$. Its first crossing is in-phase, at $\tau_{-1,0}=5.980926$, which lies below both the anti-phase delay $\tau_{+1,0}=6.797537$ and $\tau_P=6.045721$. At this crossing $\sigma=0.030162$ and $c_R=-0.007469$, so the first Hopf bifurcation of $E_\pm$ is supercritical for these parameters.

Let $\delta=\tau-\tau_{s,0}$. We compare the simulations with the first-order predictions of Subsection~\ref{subsec:nf-direction} as $\delta\to0$ along each branch
\[
\frac{\mathcal A_1^2}{\delta}\to\frac{4}{\mu_2},\qquad
\frac{T-T_0}{\delta}\to\frac{T_0T_2}{\mu_2},\qquad
\frac{\beta}{\delta}\to-2\sigma.
\]
For each branch, we estimate the slopes by fitting $a\delta+b\delta^2$ to simulations at four values of $\delta$ by least squares. We report the linear coefficient $a$. The values of $\delta$ are $0.001$, $0.002$, $0.004$ and $0.008$ for S1, S1$'$ and S2 at $E_0$, and $0.00025$, $0.0005$, $0.001$ and $0.002$ for S4. The radial exponent is measured at $\delta=0.002$, $0.004$ and $0.008$ for S1 and S2 at $E_0$, and at $\delta=0.0005$, $0.001$ and $0.002$ for S4. To estimate the radial exponent $\beta$, we use the approach of the per-cycle amplitude to its limiting value
\[
\left|\mathcal A_1(t)-\mathcal A_1(\infty)\right|\propto e^{\beta t},
\]
over relative deviations from $10^{-6}$ to $10^{-2}$. For S1, S2 at $E_0$, and S4, we choose initial histories in the corresponding invariant subspace $V_-$ or $V_+$ to isolate the radial direction of each branch.
On the subcritical branch at $E_+$, the periodic solutions exist for $\delta<0$ and are repelling. We computed these solutions for $\delta\in\{-0.004,-0.008,-0.016,-0.032\}$ using the initial history
\[
E_++2\varepsilon\operatorname{Re}(ve^{i\omega\theta}),\qquad \theta\in[-\tau,0].
\]
For each $\delta$, we used bisection in $\varepsilon$ to locate the threshold between decay to $E_+$ and escape to the large anti-phase orbit. The bisection is geometric, starts from the interval between $0.2$ and $3$ times the predicted value $\sqrt{\delta/\mu_2}$ of $\varepsilon$, and uses $36$ steps, so the final interval has relative width below $10^{-10}$. Near this threshold, the solution remained close to the unstable periodic orbit for $900$ to $3300$ time units. We measured its amplitude, period, and cycle mean over this interval.

\begin{figure}[htp]
\centering
\includegraphics[width=\textwidth]{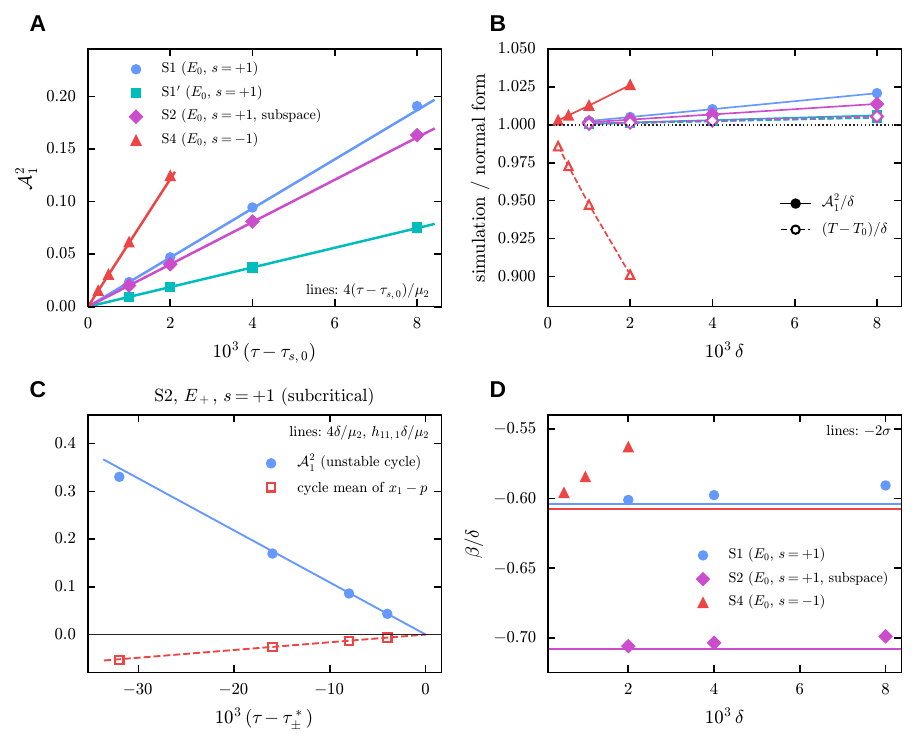}
\caption{Normal form of Section~\ref{sec:3} versus simulation. (A) Squared amplitude $\mathcal A_1^2$ of $x_1$ on the bifurcating periodic solutions of $E_0$ versus $\tau-\tau_{s,0}$; the markers are simulations and the lines the prediction $4(\tau-\tau_{s,0})/\mu_2$. (B) Ratio of simulation to theory; filled markers are for $\mathcal A_1^2/\delta$ and open markers for $(T-T_0)/\delta$. (C) Subcritical branch of $E_+$ for set S2 versus $\tau-\tau^*_\pm<0$. The circles are the squared amplitude of the unstable periodic solution and the squares its cycle mean $\overline{x_1}-p$; the lines are the predictions $4\delta/\mu_2$ and $h_{11,1}\delta/\mu_2$. (D) Radial exponent $\beta/\delta$ of the stable branches; the lines are the prediction $-2\sigma$.}
\label{fig:nf}
\end{figure}

Table~\ref{tab:nf-sim} and Figure~\ref{fig:nf} compare the numerical results with the normal form. In Figure~\ref{fig:nf}B, the ratios of the simulated values to the first-order predictions approach $1$ as $\delta\to0$. Their deviations from $1$ are of order $\delta$, consistent with corrections of order $\delta^2$ to the first-order predictions.
The computed branch at $E_+$ confirms the subcritical direction. The fit gives $-10.888$ for the limiting value of $\mathcal A_1^2/\delta$, compared with the prediction $4/\mu_2=-10.898$. The fitted period slope is $4.2785$, compared with the predicted value $4.2788$. For the cycle mean displacement $\overline{x_1}-p$, the simulations give $1.6195\,\delta$ to first order. The second-order mean displacement is $r^2h_{11,1}$, where $r^2=\delta/\mu_2$ and~\eqref{eq:nf-h11-explicit} gives $h_{11,1}=-0.5945$. The predicted displacement is therefore $(h_{11,1}/\mu_2)\,\delta=1.6196\,\delta$. Figure~\ref{fig:nf}C shows the computed and predicted displacements. Since $\delta<0$, the cycle mean of the unstable orbit shifts toward the origin.
In the original time, $T_2>0$ for S1, and the period increases along the branch with slope $dT/d\tau=3.2841$. For S4, $T_2<0$, and the period decreases steeply. In the rescaled time, $\widehat T_2=-0.1563$ for S1 and $\widehat T_2=-2.0473$ for S4. By Subsection~\ref{subsec:nf-direction}, each rescaled coefficient gives the same period slope $dT/d\tau$ as the corresponding original-time coefficient.

\begin{table}[htp]
\centering\small\setlength{\tabcolsep}{4pt}
\caption{First-order predictions of Section~\ref{sec:3} compared with simulation, with $\delta=\tau-\tau_{s,0}$ and $T_0=2\pi/\omega_s$. The simulated values are the coefficients $a$ of least-squares fits $a\delta+b\delta^2$ over four values of $\delta$. For S2 at $E_0$ the runs are inside $V_-$. For S2 at $E_\pm$ the periodic solutions are unstable and exist for $\delta<0$; they were computed by bisection as described in Subsection~\ref{subsec:num-nf}. A dash means not measured.}
\label{tab:nf-sim}
\begin{tabular}{lllllllll}
\toprule
Set & Eq. & $s$ & \multicolumn{2}{c}{$\mathcal A_1^2/\delta$} & \multicolumn{2}{c}{$(T-T_0)/\delta$} & \multicolumn{2}{c}{$\beta/\delta$} \\
\cmidrule(lr){4-5}\cmidrule(lr){6-7}\cmidrule(lr){8-9}
 & & & $4/\mu_2$ & simulation & $T_0T_2/\mu_2$ & simulation & $-2\sigma$ & simulation \\
\midrule
S1 & $E_0$ & $+1$ & $23.350$ & $23.346$ & $3.2841$ & $3.2841$ & $-0.6039$ & $-0.6045$ \\
S1$'$ & $E_0$ & $+1$ & $9.340$ & $9.339$ & $3.2841$ & $3.2841$ & $-0.6039$ & -- \\
S4 & $E_0$ & $-1$ & $60.618$ & $60.574$ & $-527.8026$ & $-525.2383$ & $-0.6076$ & $-0.6063$ \\
S2 & $E_0$ & $+1$ & $20.112$ & $20.110$ & $2.3814$ & $2.3814$ & $-0.7077$ & $-0.7082$ \\
S2 & $E_\pm$ & $+1$ & $-10.898$ & $-10.888$ & $4.2788$ & $4.2785$ & $-0.5198$ & -- \\
\bottomrule
\end{tabular}
\end{table}

\section{Conclusions}
\label{sec:5}

We have studied a two-neuron network with inertial coupling, a discrete delay $\tau$ in the self-feedback, and a distributed delay in the coupling. For a general kernel, Theorem~\ref{thm:equilibria} gives the origin $E_0$ as an equilibrium for all parameter values and a symmetric pair of equilibria $E_\pm$ when $A_1A_2>1$. Under this condition, $E_0$ is unstable for all $\tau$ by Theorem~\ref{thm:unstable}. As $A_1A_2$ crosses $1$, the nonzero equilibria $E_\pm$ bifurcate from $E_0$, and by Theorems~\ref{lem2}--\ref{th3} a real characteristic root passes through zero. This crossing exchanges the stability of $E_0$ only if all remaining roots lie in the open left half-plane. For the weak gamma kernel with $\xi=0.5$ and $\gamma=1$, the condition on the remaining roots requires $\tau<0.5953$, well below the upper bound $2\xi+\gavg=2$ from the zero-root condition alone.

For the weak gamma kernel, the linear chain trick gives a system with one discrete delay whose characteristic function factors as $\Delta_+\Delta_-$. By Proposition~\ref{prop:filter-form}, each factor is the sum of the single-neuron function $P$ and a coupling term filtered by the first-order low-pass filter $F(\lambda)=\gamma/(\gamma+\lambda)$. The filter attenuates each harmonic and delays it by less than the mean delay $\gavg$. At $\tau=0$, Theorem~\ref{thm:local_stability} shows that $E^*$ is locally asymptotically stable if
\[
\sqrt{A_1A_2}\,\sech(p)\;\sech(q)<\min\{1,\mathcal H(\xi,\gamma)\}
\]
and unstable if the reverse strict inequality holds.
When $\xi<(\sqrt{2}-1)/2$, there are filter rates $\gamma$ for which $\mathcal H(\xi,\gamma)<1$. For these rates, the filter alone destabilizes the anti-phase mode of $E_0$ at $\tau=0$ when $\mathcal H(\xi,\gamma)<\sqrt{A_1A_2}<1$. On the boundary $K=\mathcal H(\xi,\gamma)<1$, the linearization has a pair of roots on the imaginary axis, and Remark~\ref{rem:boundary} shows that the stability of $E^*$ is then decided by the sign of the real part of the cubic coefficient.

For $\tau>0$, we have derived the critical delays in~\eqref{eq:critical_tau} for the anti-phase branch $s=+1$ and the in-phase branch $s=-1$. When $K<\min\{1,\mathcal H(\xi,\gamma)\}$, Proposition~\ref{prop:chart} shows that each factor has exactly one crossing frequency and that every crossing is destabilizing. The equilibrium is therefore stable for $\tau$ below the smaller of the two first critical delays and unstable above it. By Lemma~\ref{lem:tauP}, all solutions are bounded for $\tau<\tau_P$, where $\tau_P$ is the delay at which the uncoupled neuron loses stability.
In Section~\ref{sec:3}, we have derived a closed-form expression for the cubic coefficient $c$ using the normalization $\ell^{\mathsf T}D'(i\omega)v=1$, which accounts for the delay. From $c$, we have obtained the direction coefficient $\mu_2$, the radial exponent $\beta_2$, and the period coefficient $T_2$. At the first crossings of $E_0$ in all parameter sets considered, the Hopf bifurcation is supercritical, and the amplitude ratio $\mathcal A_2/\mathcal A_1$ tends to $\sqrt{A_1/A_2}$ at onset. At $E_\pm$, the criticality depends on the parameters. For $A_1=A_2=1.5$ and $\gamma=1$, the first Hopf bifurcation is subcritical with $c=0.0954+0.1406\,i$, and the quadratic terms in the expansion of $\tanh$ contribute approximately $60\%$ of the real part of $c$ through $h_{20}$ and $h_{11}$. For $A_1=A_2=1.1$, $\xi=2$ and $\gamma=0.5$, the first Hopf bifurcation of $E_\pm$ is supercritical.

The simulations in Section~\ref{sec:4} reproduce the critical delays to within $2\times10^{-9}$ and the crossing speeds with relative errors below $10^{-5}$. They also agree with the first-order predictions of the normal form for the amplitude, period, and radial exponent. For the unstable periodic solutions on the subcritical branch at $E_+$, the amplitude, period, and mean displacement agree with the predictions to three or four digits.
For the parameter set with $A_1=A_2=1.5$ and $\gamma=1$, the simulations show that a large anti-phase periodic solution originating at the unstable $E_0$ coexists with the stable equilibria $E_\pm$. This coexistence produces hysteresis over the interval $0.5104\lesssim\tau<\tau^*_\pm$, where $\tau^*_\pm\approx0.8903$. For $\xi=0.5$ and $A_1=A_2=0.8$, the filter rate determines which oscillation mode appears first. The anti-phase mode appears first when $\gamma<\gamma_{dH}$, and the in-phase mode appears first when $\gamma>\gamma_{dH}$, where $\gamma_{dH}\approx6.77$.

Two questions remain for future work. First, at $\gamma=\gamma_{dH}$, the anti-phase and in-phase pairs of characteristic roots reach the imaginary axis at the same delay, giving a double Hopf point. A center-manifold reduction at this codimension-two point would determine whether the interaction of the two modes gives rise to stable mixed-mode oscillations or quasiperiodic tori. It would also describe the transition between anti-phase and in-phase oscillations as $\gamma$ crosses $\gamma_{dH}$.
Second, for a kernel of order $k$ in~\eqref{main_model_gamma_v2}, the transfer function is the $k$th power of the first-order filter 
\[
F(\lambda)^k=\frac{\gamma^k}{(\gamma+\lambda)^k}.
\]
To compare kernels at the same mean delay $\gavg=k/\gamma$, we vary $\gamma$ with $k$. At a fixed mean delay, a higher-order kernel produces a larger phase lag at each positive frequency. The factorization of the characteristic equation and the normal-form computation both extend to higher-order kernels. It remains to determine how $k$ affects the critical delays, which oscillation mode appears first, and whether the Hopf bifurcations are supercritical or subcritical.

\section*{Funding}
This work received no funding.    
\section*{Competing interests}
The authors declare that they have no competing interests.
\section*{Author contributions}
I.A.-D.: Conceptualization, Methodology, Software, Visualization, Formal analysis, Writing -- original draft, Writing -- review and editing.
B.R.: Conceptualization, Methodology, Formal analysis, Writing -- original draft, Writing -- review and editing.
H.A.: Software, Visualization, Writing -- original draft, Writing -- review and editing.
All authors read and approved the final manuscript. 
\section*{Data availability}
No empirical datasets were used in this study. All numerical data were generated computationally from the mathematical  model using the parameter values and numerical procedures reported in the manuscript. 
\section*{Ethics approval}
Not applicable. This article does not contain studies with human participants or animals performed by any of the authors.


\bibliographystyle{ieeetr}   
\bibliography{References}

\end{document}